\documentclass[12pt,letterpaper,leqno]{amsart}
\usepackage[letterpaper,textwidth=33.5pc,textheight=655pt,centering]{geometry}
\usepackage{microtype}
\usepackage{graphicx}

\usepackage{mathtools,amssymb}
\usepackage{tikz}
\usepackage{float}
\newcommand{\st}{\mathrm{st}}
\colorlet{ink}{black}
\colorlet{sea}{black}
\newcommand{\proofstep}[1]{\par\smallskip\noindent\emph{#1.}\enspace}
\usepackage[unicode,hidelinks,bookmarksnumbered,bookmarksopen,bookmarksopenlevel=0]{hyperref}
\usepackage{bookmark}
\makeatletter
\renewcommand{\part}{\@startsection{part}{0}{\z@}%
  {\linespacing}{.8\linespacing}{\normalfont\large\bfseries\centering}}
\makeatother
\hypersetup{
  pdftitle={The all-genus LG/CY correspondence for Fermat hypersurfaces and diagonal quotients},
  pdfsubject={Gromov-Witten theory and Fan-Jarvis-Ruan-Witten theory},
  pdfauthor={Huai-Liang Chang, Qian Chao, Huijun Fan},
  pdfkeywords={LG/CY correspondence, Fermat quintic, analytic continuation, mixed-spin-P fields}}
\allowdisplaybreaks[2]

\numberwithin{equation}{section}
\newtheorem{theorem}{Theorem}[section]
\newtheorem{maintheorem}[theorem]{Main Theorem}
\newcommand{\introstep}[1]{\par\medskip\noindent\textit{#1.}\enspace}
\newtheorem{proposition}[theorem]{Proposition}
\newtheorem{lemma}[theorem]{Lemma}
\newtheorem{corollary}[theorem]{Corollary}
\theoremstyle{remark}
\newtheorem*{remark}{Remark}

\newcommand{\C}{\mathbb C}
\newcommand{\Y}{\mathcal Y}
\newcommand{\sH}{\mathcal H}
\newcommand{\CY}{\mathrm{C}}
\newcommand{\LG}{\mathrm{L}}
\newcommand{\Z}{\mathbb Z}
\newcommand{\M}{\overline{\mathcal M}}
\newcommand{\LL}{\mathcal L}
\newcommand{\cA}{\mathcal A}
\newcommand{\cV}{\mathcal V}
\newcommand{\cD}{\mathcal D}
\newcommand{\id}{\mathrm{id}}
\newcommand{\transpose}{\mathsf t}
\newcommand{\one}{\mathbf 1}
\newcommand{\cont}{\boldsymbol{c}} 
\newcommand{\bpsi}{\bar\psi}
\newcommand{\qv}{\mathbf q}
\newcommand{\pv}{\mathbf p}
\newcommand{\tv}{\mathbf t}
\newcommand{\bbE}{\mathbb E}
\newcommand{\dd}{\mathrm d}
\newcommand{\ii}{\mathrm i}
\newcommand{\Gr}{\operatorname{gr}}
\newcommand{\Res}{\operatorname{Res}}
\newcommand{\pt}{\mathrm{pt}}
\newcommand{\eul}{\mathrm e}
\newcommand{\ang}[1]{\left\langle #1\right\rangle}
\newcommand{\ft}{\mathfrak t}
\newcommand{\ev}{\mathrm{ev}}
\newcommand{\UU}{\mathbb U}
\newcommand{\Proj}{\mathbb P}

\newcommand{\arx}[1]{\href{https://arxiv.org/abs/#1}{\mbox{\textup{arXiv:#1}}}}
\newcommand{\doi}[2]{\href{https://doi.org/#1}{\emph{#2}}}

\ifdefined\pdfannot
\makeatletter
\ExplSyntaxOn
\NewDocumentCommand{\CitationText}{m m}{
  \group_begin:
    \tl_set:Nn \l_tmpa_tl {#2}
    \regex_replace_all:nnN {\cM.} {} \l_tmpa_tl
    \tl_trim_spaces:N \l_tmpa_tl
    \pdfstringdefDisableCommands{
      \def\M##1##2{M\unichar{"0305}(##2)}
      \def\mathbb##1##2##3{P\unichar{"2074}}
      \def\doi##1##2{##2}
      \def\arx##1{arXiv:##1}
    }
    \exp_args:Nc \pdfstringdef {citetip@cite.#1} {\l_tmpa_tl}
  \group_end:
}
\ExplSyntaxOff
\let\CiteBibitem\bibitem
\long\def\bibitem#1#2\par{%
  \if@filesw
    \immediate\write\@auxout{\string\CitationText{#1}{\unexpanded{#2}}}%
  \fi
  \CiteBibitem{#1}#2\par}
\let\CiteStartLink\Hy@StartlinkName
\def\Hy@StartlinkName#1#2{%
  \CiteStartLink{#1%
    \ifcsname citetip@#2\endcsname /Contents(\csname citetip@#2\endcsname)\fi
  }{#2}}
\newcount\CiteID
\def\CiteFields{}
\AtBeginDocument{%
  \begingroup
  \setbox\z@\hbox to 1bp{\vrule height1bp width0pt\hss}%
  \immediate\pdfxform\z@ \xdef\CiteBlank{\the\pdflastxform\space 0 R}%
  \endgroup}
\let\CiteHyperLink\hyper@link
\def\hyper@link#1#2#3{%
  \CiteHyperLink{#1}{#2}{#3}%
  \ifcsname citetip@#2\endcsname
    \begingroup
    \setbox\z@\hbox{#3}%
    \global\advance\CiteID\@ne
    \hbox to 0pt{\kern-\wd\z@
      \pdfannot width\wd\z@ height\ht\z@ depth\dp\z@{%
        /Subtype/Widget /FT/Btn /Ff 65536 /T(ref\the\CiteID)
        /TU(\csname citetip@#2\endcsname) /Contents(\csname citetip@#2\endcsname)
        /AP<</N \CiteBlank>> /BS<</W 0>> /H/N /F 0
        /A<</S/GoTo/D(#2)>>}\hss}%
    \xdef\CiteFields{\CiteFields\space\the\pdflastannot\space 0 R}%
    \endgroup
  \fi}
\AtEndDocument{\ifnum\CiteID>0
  \pdfcatalog{/AcroForm<</Fields[\CiteFields]>>}\fi}
\makeatother
\fi

\title[The all-genus LG/CY correspondence for Fermat hypersurfaces]
  {\mbox{The all-genus LG/CY correspondence for}\\
   \mbox{Fermat hypersurfaces and diagonal quotients}}

\author{Huai-Liang Chang}
\address{Institute for Math and AI \& School of Mathematics and Statistics, Wuhan University, Wuhan, Hubei, China}
\email{hlchang@whu.edu.cn}

\author{Qian Chao}
\address{School of Mathematics and Statistics, Wuhan University, Wuhan, Hubei, China}
\email{chao818@whu.edu.cn}

\author{Huijun Fan}
\address{School of Mathematics and Statistics, Wuhan University, Wuhan, Hubei, China}
\email{fanhuijun@whu.edu.cn, fanhj@math.pku.edu.cn}
\thanks{The first author was supported
by NSFC 12425102. The third author was
supported by NSFC 12690010, NSFC 12690013 and 2026AFA008 (NSF of Hubei Province).}

\subjclass[2020]{Primary 14N35, 14J33. Secondary 14H10, 53D45}
\keywords{Mixed-spin-$P$ fields, LG/CY correspondence,
Gromov--Witten theory, FJRW theory, analytic continuation}

\begin{document}

\begin{abstract}
For the Fermat quintic, we prove the CY/LG correspondence in all genera.
The key to the proof is that CY/LG analytic continuation is intrinsic
to the geometry of the moduli space of mixed-spin-$P$ (MSP) fields
and is encoded in its $R$-matrices.

We also state the all-genus correspondence for weighted Fermat
Calabi--Yau hypersurfaces without quadratic terms and their diagonal
quotients. The correspondence includes the primitive sectors.
\end{abstract}

\maketitle
\raggedbottom

\section{Introduction}\label{sec:intro}
The Landau--Ginzburg/Calabi--Yau (LG/CY) correspondence arose in the
late 1980s from the observation that the polynomial defining a
Calabi--Yau hypersurface also serves as the superpotential of a
Landau--Ginzburg model \cite{GVW,VW}. In 1993 Witten \cite{Witten}
realized the sigma model on the hypersurface and the Landau--Ginzburg
orbifold as two phases of a single gauged linear sigma model.
Fan--Jarvis--Ruan--Witten (FJRW) theory \cite{FJR} provided the
Landau--Ginzburg counterpart of Gromov--Witten (GW) theory.
For the Fermat quintic, Chiodo and Ruan \cite{CR} showed that a
symplectic transformation identifies the two genus-zero Lagrangian
cones after analytic continuation. They conjectured that its
quantization in the sense of Givental \cite{Giv} relates the total
descendant potentials up to a constant. Guo and Ross \cite{GR}
proved the genus-one case.
To study the correspondence in all genera, the first author,
Jun~Li, Weiping~Li, and Melissa~C.~C.~Liu \cite{MSP,MSPR} developed
the moduli space of mixed-spin-$P$ (MSP) fields. It is a master
space interpolating between the GW and FJRW cohomological field
theories (CohFTs). The two phases can occur on different components
of the same curve.

For the Fermat~quintic
\[
 Y=\{W=0\}\subset\Proj^4,\qquad W=x_1^5+\cdots+x_5^5,
\]
torus localization gives a graph sum in which stable maps and
$5$-spin curves contribute GW invariants of $Y$ and FJRW invariants of
$([\C^5/J],W)$, where $J=e^{2\pi\ii/5}\id$.
The key to our proof is an \emph{exchange of phases} (CY with LG).
Analytic continuation exchanges the CY and LG block rows of the
inverse MSP $R$-matrix and fixes the point row.

We write $\CY$ for the Calabi--Yau phase at level~$0$,
$\pt$ for the point at level~$1$, and $\LG$ for the Landau--Ginzburg
phase at level~$\infty$. The MSP state space and its unit are
\[
 \sH=\sH_{\CY}\oplus\C\one_\pt\oplus\sH_{\LG},\qquad
 \one_M=(\one_{\CY},\one_\pt,\one_{\LG}).
\]
Here $\sH_{\CY}$ is the ambient GW space and $\sH_{\LG}$ the narrow
FJRW space. The full CohFTs $\Omega^\CY,\Omega^\LG$ restrict to
partial CohFTs on these summands.

\emph{The space on which the $R$-matrix acts.}
For a state space $V$, let
\[
 \mathcal S(V)=
 \prod_{\substack{g,n\ge0\\2g-2+n>0}}
 \left(H^*(\M_{g,n},\C)\otimes(V^\vee)^{\otimes n}\right)^{S_n}_{\bar 0}.
\]
The superscript $S_n$ denotes invariance under simultaneous permutation
of the markings and inputs \cite[Definition~0.3, axiom~(i)]{PPZ}.
The subscript $\bar 0$ selects tensors of even total parity.
Thus each $\Omega_{g,n}\colon V^{\otimes n}\to H^*(\M_{g,n},\C)$
preserves parity.
We impose no gluing or unit axiom. Write $\mathcal S_+(V)$ for the
product over $n>0$. We extend scalars separately in each factor.

For the MSP pairing $\eta$ of \eqref{eq:mixedeta}, the group
\[
 \mathcal G_\eta=
 \bigl\{R(z)\in\operatorname{End}(\sH)[[z]]
       \mid R(-z)^\transpose\eta R(z)=\eta\bigr\}
\]
acts from the left on $\mathcal S(\sH)$ and on $\mathcal S_+(\sH)$.
We use Givental's stable graph action, extending
\cite[Definition~2.2]{PPZ} to these systems and allowing $R(0)$
to be any isometry. Section~\ref{sec:action} proves the composition
law directly on this space.

For the MSP line bundles $\LL,\mathcal N$, the variables $q,r$
record the degrees $d_0=\deg(\LL\otimes\mathcal N)$ and
$d_\infty=\deg\mathcal N$, respectively. For fixed insertions and
$2g-2+n>0$, the MSP ancestor class is
\[
 \cA^M_{g,n}(q,r)=\sum_{\mathbf d=(d_0,d_\infty)}
 q^{d_0}r^{d_\infty}\,\cA^M_{g,n,\mathbf d}.
\]
Each coefficient is the signed pushforward to $\M_{g,n}$ defined in \eqref{eq:mixed}.
Nondegeneracy bounds each degree from below, and the virtual dimension
bounds their sum from above. Thus each $\cA^M_{g,n}$ is a Laurent
polynomial in $q,s$, where $s=r^{1/5}$.

The MSP vertex theory is the direct sum
\[
 \cV=\cV^{\CY}\oplus\cV^\pt\oplus\cV^{\LG}.
\]
The summands are the twisted GW, point and FJRW theories at
levels $0,1,\infty$, respectively. Each $\cV^i$ includes the sum
of all unmarked rational tails at that level, as in \eqref{eq:three}.
A vertex with inputs from different levels contributes zero.
Summing rational chains gives the leg factor $R^{-1}(\bpsi)$
of \eqref{eq:inverseR}. MSP localization then gives
\[
 \cA^M=R\cV\quad\text{in }\mathcal S_+(\sH),\qquad
 R=R_{\mathrm{MSP}}\in\mathcal G_\eta .
\]
Here the coefficients lie in $\C[[q,s]][s^{-1}]$. Both $\cA^M$ and
$\cV$ fail the CohFT gluing axiom at nonseparating nodes on $\sH$.
The group action nevertheless gives $\cV=R^{-1}\cA^M$.

\newpage
\noindent\emph{Two-parameter MSP continuation.}
Chiodo and Ruan \cite[Section~4.2, (51)--(52)]{CR} continue the
quintic periods in one variable $u=t^{-5}$. We realize their
continuation and its inverse simultaneously along a single loop
in the MSP parameters $(q,r)$. The loop exchanges the two roots
$u,u'$ of $rX^2-X-q=0$ (Section~\ref{sec:roots}). The small root
$u$ follows the Chiodo--Ruan path from the large radius point
towards the Landau--Ginzburg point. Write $F^{\cont}$ for
continuation along the loop.

Both $q$ and $r$ have winding number zero about the origin
(Section~\ref{sec:loop}). Thus $s$ returns to its initial value,
and so does the Laurent polynomial $\cA^M$.
Continuing \eqref{eq:loc} as in Section~\ref{sec:swap-proof} gives
\begin{equation*}\label{eq:square}
 R^{\cont}\cV^{\cont}=(\cA^M)^{\cont}=\cA^M=R\cV .
\end{equation*}
By the composition law \eqref{eq:compose}, the change in the
vertex theories is therefore governed by $\mathsf M=(R^{\cont})^{-1}R$.

\begin{maintheorem}[Exchange CY with LG phase inside MSP]\label{thm:swap}
Let $R_{\CY},R_\pt,R_{\LG}$ be the three block columns of $R$.
There exist invertible series $\mathsf X(z)\colon\sH_{\LG}\to\sH_{\CY}$
and $\mathsf Y(z)\colon\sH_{\CY}\to\sH_{\LG}$ in nonnegative powers
of $z$, with coefficients that are meromorphic germs in $q,r^{1/5}$, such that
\begin{equation}\label{eq:rowsmain}
 R_{\CY}^{\cont}\mathsf X=R_{\LG},\qquad
 R_\pt^{\cont}=R_\pt,\qquad
 R_{\LG}^{\cont}\mathsf Y=R_{\CY} .
\end{equation}
Equivalently, $R^{\cont}\mathsf M=R$, or
\begin{equation}\label{eq:mainmatrix}
\displaystyle
 (R^{\cont})^{-1}=\mathsf M R^{-1},\qquad
 \mathsf M=\begin{pmatrix}
        0&0&\mathsf X\\
        0&I&0\\
        \mathsf Y&0&0
    \end{pmatrix}.
\end{equation}
For $n>0$ and $2g-2+n>0$, we have
\begin{equation}\label{eq:relative}
 \cV^{\cont}=\mathsf M\cV .
\end{equation}
\end{maintheorem}

Each block row $(R^{-1})_i$ sums chains of rational curves
rooted at level $i$. Equation~\eqref{eq:mainmatrix} exchanges
levels $0$ and $\infty$ independently of the marked end.
On legs $\mathsf M^{-1}$ acts by $\mathsf X^{-1},I,\mathsf Y^{-1}$
for inputs in $\CY,\pt,\LG$, respectively.

Let $\mathcal L_{\CY}$ and $\cD_{\CY}$ denote the genus-zero cone
and the total descendant potential of the quintic with ambient GW
insertions. For their narrow FJRW counterparts $\mathcal L_{\LG}$
and $\cD_{\LG}$, we use the normalization of
\cite[Definition~4.2.1]{FJR}. Let $\UU_{\LG}$ be the symplectic map
in \eqref{eq:U}. In \cite[Conjecture~3.2.1]{CR}, Chiodo and Ruan
allow an overall constant in the quantization. We fix the lift
$\widehat{\UU_{\LG}}$ by matching the genus-one vacuum at $t=0$,
as in \eqref{eq:scaled}.

Main Theorem~\ref{thm:swap} has the following consequence.

\begin{maintheorem}[Quintic LG/CY]\label{thm:main}
Analytically continue the GW theory from small to large positive
values of $u$ along a path passing above the conifold point
$u=5^{-5}$. In the $\LG$ coordinate $t=u^{-1/5}$, we have
\begin{equation}\label{eq:mainstd}
 \mathcal L_{\CY}^{\cont}=\UU_{\LG}\mathcal L_{\LG},\qquad
 \cD_{\CY}^{\cont}=\widehat{\UU_{\LG}}\,\cD_{\LG}.
\end{equation}
The first equality identifies the two cone germs. The second holds
in every genus as an equality of Taylor series.
\end{maintheorem}

\newpage
\subsection{Idea to prove Main Theorem~\ref{thm:main} from Main Theorem~\ref{thm:swap}}\leavevmode

\introstep{1. The chains (Section~\ref{sec:graph})}
The shortest chain from a marking at level~$\infty$ to level~$0$ is
\[
 \LG \xrightarrow{\ \lambda\ } \pt \xrightarrow{\ d\ } \CY ,
 \qquad q^d r^\lambda .
\]
The block $(R^{-1})_{\CY,\LG}$ sums all chains from $\LG$ to $\CY$. Since
$(R^{-1})_{\LG,\LG}$ includes the empty chain, it is invertible
near the origin. By \eqref{eq:mainmatrix},
\[
 \mathsf X=(R^{-1})_{\CY,\LG}^{\cont}
             \big[(R^{-1})_{\LG,\LG}\big]^{-1}.
\]

\introstep{2. Insertions at level $0$ (Section~\ref{sec:gwinputs})}
For $n>0$ and $2g-2+n>0$, take all insertions in $\sH_{\CY}$.
At each marking, \eqref{eq:mainmatrix} gives
\[
 \mathsf M(z)^{-1}(\alpha,0,0)=(0,0,\mathsf X(z)^{-1}\alpha).
\]

\introstep{3. Vertices without markings (Section~\ref{sec:propagate})}
The edge tensor in \eqref{eq:relative} is
\[
 V_{\mathsf M^{-1}}(z,w)=
 \frac{\eta^{-1}-\mathsf M(z)^{-1}\eta^{-1}\mathsf M(w)^{-\transpose}}{z+w},
\]
where $\transpose$ denotes transposition. At both ends of each edge,
$\mathsf M^{-1}$ exchanges the CY and LG blocks and fixes the point
block. Thus every edge joins vertices at the same level.
Step~2 places the marked vertices at level~$\infty$, so connectedness
forces every vertex to lie there. Hence
\[
       (\cV^{\CY})^{\cont}_{g,n}=(\mathsf X\cV^{\LG})_{g,n}.
\]
Individual MSP chains may still cross levels.

\introstep{4. The pure degree (Section~\ref{sec:degree})}
For dimension reasons, only the degree-preserving part of
$\mathsf X$ contributes. Thus
\[
 \boxed{\displaystyle
 R_{\mathrm{CL}}=\frac1\kappa\Gr\mathsf X=S_{\CY}^{\cont}\UU_{\LG}S_{\LG}^{-1}.}
\]

\introstep{5. Descendants (Section~\ref{sec:quant})}
Givental's $S$-matrices account for the rational tails contracted
by stabilization. Quantizing the composite gives the descendant
correspondence in \eqref{eq:mainstd}.
\[
 \underbrace{(S_{\CY}^{\cont})^{-1}}_{\text{restore GW tails}}\,
 R_{\mathrm{CL}}\,\underbrace{S_{\LG}}_{\text{remove FJRW tails}}
 =\UU_{\LG}.
\]

\newpage
\subsection*{The weighted Fermat case}
Take positive weights $a_1,\ldots,a_N$
with greatest common divisor one, where $N\ge3$.
Write $D=\sum_i a_i$ and $l_i=D/a_i\in\Z_{\ge3}$. Set
\[
 W=\sum_i x_i^{l_i},\qquad J=(e^{2\pi\ii/l_i})_i,\qquad
 \langle J\rangle\subseteq G\subseteq\prod_i\mu_{l_i}.
\]
Let $Y=(W=0)\subset\Proj(a_1,\ldots,a_N)$ be the hypersurface in
the weighted projective stack, and set $\Y=[Y/(G/\langle J\rangle)]$.
Here $\Omega^{\CY}$ denotes the unreduced GW CohFT on the full
Chen--Ruan space $\sH_{\CY}$, and $\Omega^{\LG}$ denotes the FJRW
CohFT on the full state space $\sH_{\LG}$ of $(W,G)$.
The group $G$ need not be contained in $\mathrm{SL}_N$.

With routine modifications, the argument in the quintic case extends
to weighted Calabi--Yau hypersurfaces of Fermat type and their
diagonal quotients.

\begin{maintheorem}[Weighted Fermat LG/CY]\label{thm:weighted}
For $(W,G)$ as above with all $l_i\ge3$, analytically continue the GW
theory from small to large positive values of $u$ along a path passing
above $\prod_i a_i^{a_i}/D^D$. Set $t=u^{-1/D}$.
There is a graded symplectic isomorphism
\[
 \UU_{\LG}\colon
 \sH_{\LG}((z^{-1}))\longrightarrow\sH_{\CY}((z^{-1}))
\]
such that
\begin{equation}\label{eq:weightedmain}
 \mathcal L_{\CY}^{\cont}=\UU_{\LG}\mathcal L_{\LG},\qquad
 \cD_{\CY}^{\cont}=\widehat{\UU_{\LG}}\cD_{\LG} .
\end{equation}
\end{maintheorem}

\subsection{Earlier work}
For the global mirror symmetry approach, see \cite{CRglobal,CIR}.
Our proof uses MSP localization \cite{MSP,MSPR,Survey,Physics}
and the vanishing and comparison results of \cite{Van,CLL,NMSP}.
By retaining both MSP degrees, we can compare level~$0$ of the
$[0,1]$ theories \cite{GenusOne,CGL,BCOV} with level~$\infty$ of the
$[1,\infty]$ theory \cite{Zhang,GRspin}.

\subsection{The two roots and the periods}\label{sec:roots}
For $\sigma=\sqrt{1+4qr}\sim1$, the roots are
\begin{equation}\label{eq:roots}
 u=\frac{1-\sigma}{2r}\sim-q,\qquad
 u'=\frac{1+\sigma}{2r}\sim r^{-1}.
\end{equation}
As $\sigma$ changes sign, the periods $I^\CY(u,-z)$ and
$I^\LG((u')^{-1/5},-z)$ transform by \eqref{eq:period} and its inverse,
\[
 (I^\CY)^{\cont}=\tfrac1{\sqrt5}\UU_{\LG}I^\LG,\qquad
 (I^\LG)^{\cont}=\sqrt5\,\UU_{\LG}^{-1}I^\CY .
\]

\newpage
\begin{figure}[H]
\centering
\begin{tikzpicture}[x=1cm,y=.8cm,>=stealth,
 formula/.style={inner sep=2pt},
 expl/.style={anchor=west,align=left,font=\small,inner sep=1pt}]
 \node[formula] (a) at (0,0) {$\cA^M(q,r)$};
 \node[formula] (b) at (0,-1.14)
  {$R(\cV^{\CY}\oplus\cV^\pt\oplus\cV^{\LG})$};
 \node[formula] (c) at (0,-2.39)
  {$\cV^{\cont}=\mathsf M\cV,\quad\mathsf M=(R^{\cont})^{-1}R$};
 \node[formula] (m) at (0,-3.66)
  {$\mathsf M\colon\ \CY\longleftrightarrow\LG,\quad \pt\longmapsto \pt$};
 \node[formula] (d) at (0,-5.06)
  {$(\cV^{\CY})^{\cont}=\mathsf X\cV^{\LG}$};
 \node[formula] (e) at (0,-6.39)
  {$\xi^{2-2g-n}(\cA^{\CY}_{g,n})^{\cont}=(R_{\mathrm{CL}}\cA^{\LG})_{g,n}$};
 \node[formula] (f) at (0,-7.75)
  {$\cD_{\CY}^{\cont}=\widehat{\UU_{\LG}}\cD_{\LG}$};
 \foreach \x/\y in {a/b,b/c,c/m,m/d,d/e,e/f}
   \draw[->,semithick] (\x.south)--(\y.north);
 \node[expl] at (3.72,-.57)  {1.\enspace Sum the tails and chains.};
 \node[expl] at (3.72,-1.74) {\phantom{1.}\enspace Exchange $u$ and $u'$.};
 \node[expl] at (3.72,-3.05) {\phantom{1.}\enspace Compare the rows of $R^{-1}$.};
 \node[expl] at (3.72,-4.36) {2.\enspace Insert GW classes.\\[4pt]3.\enspace Use connectedness.};
 \node[expl] at (3.72,-5.72) {4.\enspace Take dimension $n-D_{\mathrm{in}}$.};
 \node[expl] at (3.72,-7.08) {5.\enspace Pass to descendants.};
\end{tikzpicture}
\caption{The five steps in the proof of the quintic LG/CY correspondence.}\label{fig:logic}
\end{figure}
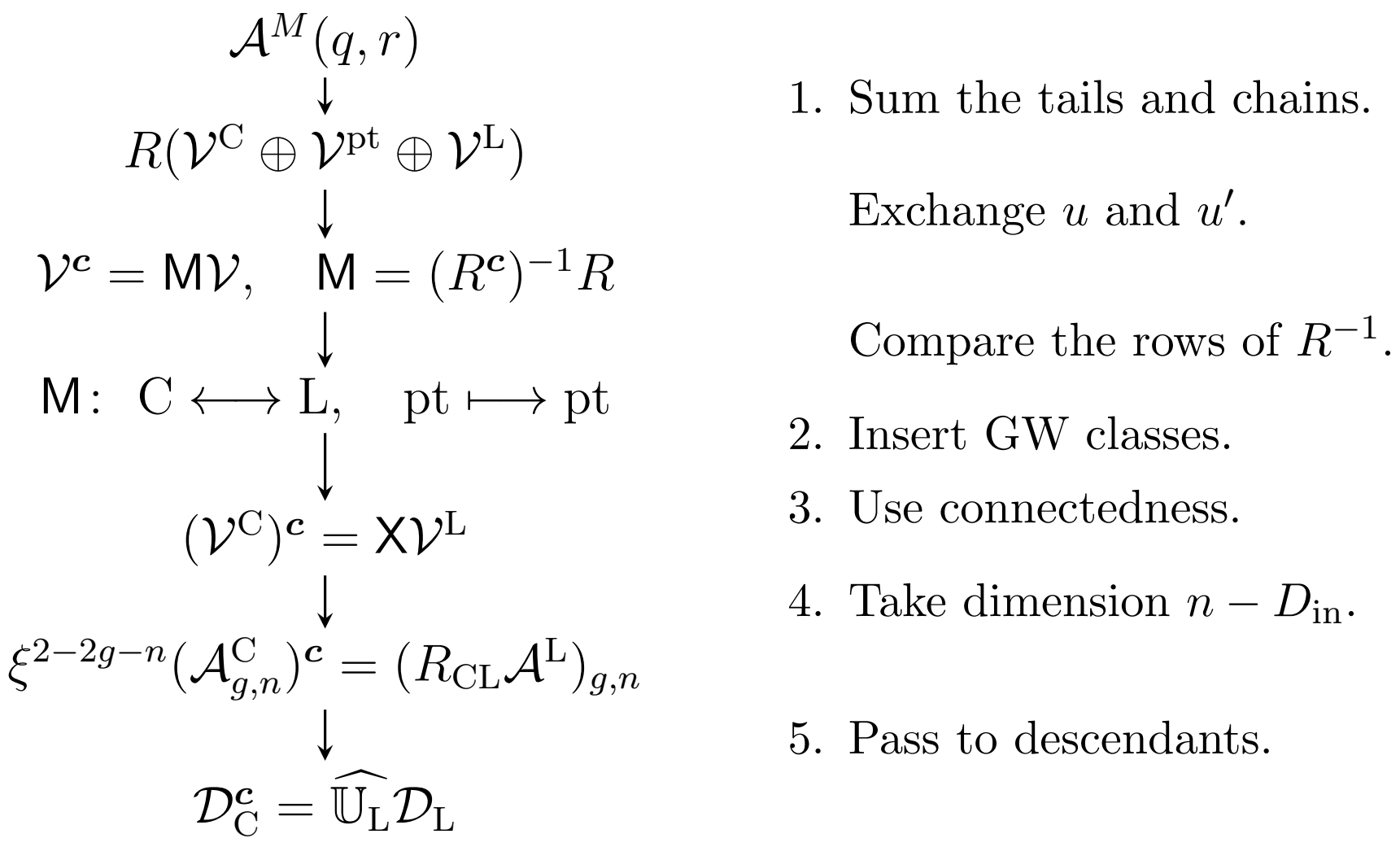

\noindent
Section~\ref{sec:quant} uses Givental's ancestor--descendant
transformation \cite{Giv} and draws heavily on Shuai Guo's
longstanding work on the quantization of MSP theory.

\subsection{AI Declaration}
\mbox{ChatGPT~6.3~Astra} discovered a loop in the two MSP parameters
$(q,r)$ and used it to combine the analytic continuations in the
$[0,1]$ and $[1,\infty]$ theories studied by Chang, Guo, You and
Zhang \cite{Gap}. Extending the formulas in
\cite[Sections~2.3 and~5.3]{Gap} that express the $R$-matrix entries
in terms of periods, \mbox{ChatGPT~6.3~Astra} obtained the analytic
continuation of the full MSP $R$-matrix along this loop
(Section~\ref{sec:exchange}).
The ancestor CY/LG correspondence in Section~\ref{sec:end} and the
calculations in Section~\ref{sec:quant} followed directly from this
discovery and are also due to \mbox{ChatGPT~6.3~Astra}.
These arguments still await independent verification.
The authors have reviewed the remaining material in Sections~1--\ref{sec:graph}.

\clearpage
\part*{Part I. The Fermat quintic}

\section{The quintic periods and the comparison map}\label{sec:thm}
We use the standard FJRW pairing throughout. This fixes the
factor $\sqrt5$ in the ratio of unit periods.

\subsection{State spaces and normalizations}\label{sec:normalizations}
Set $H=c_1(\mathcal O_Y(1))$ and
$\varphi_j=e_{J^{j+1}}$ for $0\le j\le3$
\cite[Section~5.3]{Gap}. We call the ambient and narrow states
\emph{ordinary}. Their bases, ordered by complex degree, are
\begin{equation}\label{eq:states}
\begin{array}{c|cccc}
 \deg_\C&0&1&2&3\\ \hline
 \sH_{\CY}&1&H&H^2&H^3\\
 \sH_{\LG}&\varphi_0&\varphi_1&\varphi_2&\varphi_3
\end{array}
\end{equation}
For $1\le k\le4$, $J^k$ fixes only the origin and has age $k$.
With the FJRW normalization of \cite[Definition~4.2.1]{FJR}, the pure pairings are
\begin{equation}\label{eq:physical}
 g_{\CY}(H^i,H^j)=5\one_{\{i+j=3\}},\qquad
 g_{\LG}(\varphi_i,\varphi_j)=\one_{\{i+j=3\}}.
\end{equation}
Here $\int_Y H^3=5$. At the MSP vertex the $\LG$ pairing is
$\eta_{\LG}=g_{\LG}/5$ \cite[Section~5.3]{Gap}, as in \eqref{eq:mixedeta}.

On the ambient and narrow spaces \eqref{eq:states},
$\Omega^\CY$ and $\Omega^\LG$ restrict to \emph{partial CohFTs}
\cite[Definitions~1.5--1.6]{BRZ}. The unit axiom persists.
At a separating node each primitive term vanishes by
Lemma~\ref{lem:primitive}, with one primitive insertion on
each component. A nonseparating node requires the full
diagonal. For example, pulling the genus-one class with one unit back to
$\M_{0,3}$ gives the supertrace $4-204=-200$, whereas the
ordinary diagonal alone gives $4$.

\subsection{Potentials and cone germs}\label{sec:meaning}
Write $\one_{\CY}=1$ and $\one_{\LG}=\varphi_0$
for the two units. Given a polynomial $\tv(z)=\sum_{k\ge0}t_kz^k$,
put $\qv=-z\one_i+\tv(z)$ for $i=\CY,\LG$. With $\psi$ the coarse cotangent
class, define the descendant potentials by
\[
 F_g^i(\qv)=\sum_{l,n}\frac{Q^l}{n!}
   \ang{\tv(\psi_1),\ldots,\tv(\psi_n)}^i_{g,n,l},\qquad
 \cD_i=\exp\!\left(\sum_{g\ge0}\hbar^{g-1}F_g^i\right).
\]
Here $\hbar$ records genus and $Q$ the GW degree $l$.
We include stable maps with unstable underlying curves.
In FJRW theory $l=0$. Setting absent unstable terms to zero
fixes the genus-one constants.

The loop space $\sH_i((z^{-1}))$ has polarization
$\sH_i[z]\oplus z^{-1}\sH_i[[z^{-1}]]$ and symplectic form
\[
       (f,g)\longmapsto\Res_{z=0}g_i(f(-z),g(z))\,\dd z .
\]
The cone $\mathcal L_i$ is the germ of the graph
of $\dd F_0^i$. Guo--Ross \cite[Section~2.2, (2) and footnote~4]{GR}
use $5g_{\LG}$ and $5^{1-g}F_g^{\LG}$. In genus zero raising
one index cancels the factor $5$, so the two conventions
give the same $J$-function, $S$-matrix and mirror coordinate.

The divisor equation identifies the shift by $H\log u$ at $Q=1$
with the unshifted theory at $Q=u$, including classical terms and
the induced lower triangular change of descendants. At each genus
we fix finitely many polynomial directions and compare the Taylor
coefficients of $F_g^i$ as the centers vary along the path.

\subsection{The two period bases}\label{sec:periods}
\emph{The large radius point.}
In the quintic $I$-function of \cite[Section~0.1, (0.1)--(0.2)]{CGL}
and \cite[Sections~0.1 and~1.3]{BCOV} we write $u$ for the degree
variable, reserving $q$ for MSP theory. Thus
\begin{equation}\label{eq:gwI}
 I(u,z)=z\sum_{d\ge0}u^d
 \frac{\prod_{m=1}^{5d}(5H+mz)}{\prod_{m=1}^d(H+mz)^5}
 =\sum_{j=0}^3 I_j(u)H^jz^{1-j}.
\end{equation}
Put $D=u\partial_u$. We distinguish the mirror coordinate
$\mathrm Q$ from the Novikov variable $Q$ of Section~\ref{sec:meaning}.
In the notation of \cite{CGL},
\[
 \tau_Q=H\frac{I_1}{I_0},\qquad
 \mathrm Q=u\exp(I_1/I_0),\qquad
 I_{11}=1+D(I_1/I_0).
\]
For continuation we use the logarithmic periods of
\cite[Sections~1.1 and~2.3.2]{Gap}, denoted here by $I_j^{\CY}$.
The two conventions are related by
\[
 I^{\CY}(u,z)=u^{H/z}I(u,z)=\sum_{j=0}^3 I_j^{\CY}(u)H^jz^{1-j}.
\]
In particular $I_0^{\CY}=I_0$ and $I_1^{\CY}=I_1+I_0\log u$.
At $Q=1$ this gives
\[
 \tau_{\CY}=H\frac{I_1^{\CY}}{I_0^{\CY}}
           =H\log u+\tau_Q=H\log\mathrm Q,\qquad
 I_{11}=D(I_1^{\CY}/I_0^{\CY}).
\]

\smallskip
\noindent\emph{The Landau--Ginzburg point.}
Write $I^{\LG}$ for the FJRW $I$-function in the orbifold
coordinate $t$ and the basis $\varphi_j$ of
\cite[Section~5.3]{Gap}. Its components are
\begin{equation}\label{eq:lgI}
 \begin{aligned}
 I^{\LG}(t,z)&=\sum_{j=0}^3 I_j^{\LG}(t)\varphi_j z^{1-j},\\
 I_j^{\LG}(t)&=\sum_{m\ge0}
   \frac{\big((j+1)/5\big)_m^5}{(5m+j)!}\,t^{5m+j+1},
                         \qquad 0\le j\le3 .
 \end{aligned}
\end{equation}
Here $(x)_m$ is the rising factorial. Our $I^{\LG}$ is $t$ times
the $I$-function of \cite[Section~2.3, footnote~5]{GR}, so
$I_0^{\LG}(t)=t+O(t^6)$. In the notation of \cite[Section~5.3]{Gap},
\[
 \mathsf q=t^5/5^5,\qquad D_{\LG}=\tfrac{t}{5}\partial_t,\qquad
 \tau_{\LG}(t)=\frac{I_1^{\LG}(t)}{I_0^{\LG}(t)}\,\varphi_1 .
\]

\smallskip
\noindent\emph{Why can the two rows $(R^{-1})_{\CY}$ and
$(R^{-1})_{\LG}$ be exchanged?}
In the coordinate $x=u=t^{-5}$, the two period bases solve the same
Picard--Fuchs equation \cite[Section~4.2]{CR}
\[
 \left[D^4-5x\prod_{j=1}^4(5D+j)\right]f=0,\qquad D=x\partial_x.
\]
At $0$, a basis consists of $\sum_{d\ge0}(5d)!\,x^d/(d!)^5$ and
three logarithmic solutions. At $\infty$, the FJRW periods have
leading powers $x^{-j/5}$ for $1\le j\le4$. Section~\ref{sec:roots}
describes the change of basis. Proposition~\ref{prop:exchange}
accounts for the endpoint factors and ancestor coordinates, compares
the rows column by column, and shows that the point row is fixed.

\subsection{The symplectic transformation}\label{sec:periodmap}
For $u=t^{-5}$ and the pairings \eqref{eq:physical}, define
$U=\UU_{\LG}$ on ordinary states by the following formula for $1\le k\le4$,
\begin{equation}\label{eq:U}
 U(z)\varphi_{k-1}=\frac{z^{k-1}}{\sqrt5}
 \frac{\Gamma(1-H/z)^5}
      {\Gamma(1-5H/z)\Gamma(1-k/5)^5}
 \frac{\pi e^{\pi\ii(-H/z+k/5)}}{\sin\pi(-H/z+k/5)} .
\end{equation}
Let $J_\tau(-z)$ denote the point of the cone with polynomial
part $-z\one+\tau$, with $Q=1$ in the GW theory.
For $I^{\CY}$ and $I^{\LG}$ of Section~\ref{sec:periods} we have
\begin{equation}\label{eq:period}
 \begin{aligned}
 I^{\CY}(u,-z)&=I_0^{\CY}(u)J_{\tau_{\CY}}(-z),\\
 I^{\LG}(t,-z)&=I_0^{\LG}(t)J_{\tau_{\LG}}(-z),\\
 U(z)I^{\LG}(t,-z)&=\sqrt5\,(I^{\CY})^{\cont}(u,-z).
 \end{aligned}
\end{equation}

The first two identities are the mirror theorems
\cite[Theorems~2.1--2.2]{GR}, \cite[Sections~3.4--3.5]{CIR}.
The third is the continuation formula of Chiodo and Ruan
\cite[arXiv version, proof of Corollary~4.2.4, p.~28, last display]{CR}.
With their $q=u$ and $z$ replaced by $-z$, the coefficient of
$\omega_k^{\mathrm{FJRW}}(t)=I_{k-1}^{\LG}(t)$ in their continued
$I$-function is $(-z)^{2-k}U(z)\varphi_{k-1}/\sqrt5$ in the
normalization of \eqref{eq:U}.

Dividing the last identity in \eqref{eq:period} by $I_0^\LG$ gives the $J$-function identity of Guo and Ross
\cite[arXiv version, (10) and proof of Proposition~4.1, pp.~10--11]{GR}
in the normalization \eqref{eq:physical},
\begin{equation}\label{eq:fullU}
 U(z)J_{\tau_{\LG}}(-z)=\xi(t)J_{\tau_{\CY}}^{\cont}(-z),\qquad
 \xi(t)=\frac{\sqrt5\,(I_0^{\CY})^{\cont}(u)}{I_0^{\LG}(t)} .
\end{equation}
The polynomial parts give the two Taylor centers
\begin{equation}\label{eq:centers}
 \qv_{\LG}^*=-z\one_{\LG}+\tau_{\LG},\qquad
 \qv_{\CY}^*=\xi(-z\one_{\CY}+\tau_{\CY}^{\cont}).
\end{equation}

We quantize $U$ in the Birkhoff order of \cite[Section~3]{GR}.
To fix the scalar left undetermined in \cite[Conjecture~3.2.1(2)]{CR}
and \cite[Theorem~3.3]{GR}, we match the genus-one vacua at $t=0$,
choosing the logarithm so that
\begin{equation}\label{eq:scaled}
 \lim_{t\to0}[\hbar^0]\log(\widehat U\cD_{\LG})(\qv_{\CY}^*)
     =\lim_{t\to0}(F_1^{\CY})^{\cont}(\qv_{\CY}^*).
\end{equation}
To evaluate the right side in Section~\ref{sec:vacuum}, we use
the integrated genus-one dilaton equation
\cite[Section~3.2, (4)--(5)]{GR}. For $i=\CY,\LG$ we have
\begin{equation}\label{eq:natural}
 F_1^i(\lambda\qv)=F_1^i(\qv)-d_1\log\lambda,\qquad
 d_1=\ang{\psi\one_i}^{i}_{1,1,0}
       =\frac{\chi(Y)}{24}=-\frac{25}{3}.
\end{equation}

\section{MSP localization}\label{sec:mark}

\subsection{Degrees and insertions}
On the quintic MSP stack $\mathcal W_{g,\gamma,\mathbf d}$
with marking types $\gamma$ and degrees $\mathbf d=(d_0,d_\infty)$,
write $(\phi,\rho,\mu,\nu)$ for the fields
$(\varphi,\rho,\nu_1,\nu_2)$ of \cite[Definition~2.2]{MSP}.
The torus $T=\C^*$ scales $\mu$ with weight $\ft$
($t_1$ for $N=1$ in \cite[Section~0.2]{CGL}).
We set $\ft=-1$ after equivariant pushforward.
On a fixed curve the loci of levels $0,1,\infty$ are given by
$\mu=0$, $\phi=\rho=0$ and $\nu=0$, respectively
\cite[Definition~2.2]{MSPR}.

At a $(1,\rho)$ marking, $\rho=0$ forces $\nu\ne0$. Thus
$\ev_i=[\phi_1:\cdots:\phi_5:\mu/\nu]|_{\Sigma_i}$ takes values
in $\Proj^5$ \cite[(2.12)]{MSP}. The equivariant hyperplane
class $p$ restricts to $H$ on $Y$ and to $-\ft$ at $\pt=[0:\cdots:0:1]$
\cite[(2.4)]{Gap}. At each such marking take $\alpha_i=p^4$ or
$p^j-p^4$ to select $\one_\pt$ or $H^j$ after specialization, $0\le j\le3$.
At the narrow markings $i\in S_\infty$, $\gamma_i=J^{k_i}$
specifies $\varphi_{k_i-1}$, $1\le k_i\le4$.

\subsection{The mixed Laurent polynomial}\label{sec:finite}
Put $\beta=\prod_{i\notin S_\infty}\ev_i^*\alpha_i$.
For stable $(g,n)$ let $\st$ stabilize the coarse curve. Since
the localized class has proper support \cite[Theorem~1.1]{MSP}, set
\begin{equation}\label{eq:mixed}
 \cA^M_{g,n}=
 \left.\sum_{\mathbf d}(-1)^{5\chi(\LL)}q^{d_0}r^{d_\infty}
   \st_*\!\left(\beta\cap[\mathcal W_{g,\gamma,\mathbf d}]^{\mathrm{vir}}_{\mathrm{loc}}\right)
 \right|_{\ft=-1}.
\end{equation}
We claim that \eqref{eq:mixed} lies in $s^{2-2g-n}H^*(\M_{g,n})[q,s]$.
For $(0,2)$ the integral with fixed cotangent powers lies in $\C[q,s]$.

Before torus localization, a term of $\beta$ of codimension $b$
pushes forward to $A_T^{b+3g-3+n-\operatorname{vdim}\mathcal W}(\M_{g,n})$.
Since $T$ acts trivially, $A_T^*(\M_{g,n})=A^*(\M_{g,n})[\ft]$
has no negative degrees. A nonzero pushforward requires
\cite[Proposition~2.9, (2.6)]{MSP}
\[
 \operatorname{vdim}\mathcal W\le b+3g-3+n,\quad\text{equivalently}\quad
 d_0+d_\infty\le b+4g-4+\tfrac45\sum_{i\in S_\infty} k_i .
\]

At stacky points $\mu,\rho\ne0$, so $\LL\mathcal N$ and $\mathcal N^5$
descend. The degree calculation in
\cite[arXiv version, proof of Proposition~4.7, p.~31]{MSP} gives
$d_0\ge0$ and $5d_\infty\ge2-2g-n$. For the corresponding calculation
without markings, see \cite[Section~5.3, proof of Theorem~1.1]{MSPR}.
Thus only finitely many bidegrees contribute.

\subsection{Localization}\label{sec:localization}
We apply the vanishing theorem of Chang--Li
\cite[Definition~1.1 and Theorem~1.2]{Van} after pushforward to a
proper enlargement, with the exception of pure loops in $(1,0)$. The fixed
component is open and closed \cite[Proposition~2.23]{MSPR}.
Insertions, cotangents and inverse Euler classes extend, so the
projection formula applies before cutting. Only $01$ and $1\infty$
edges remain \cite[Definition~2.35 and Proposition~3.4]{MSPR}.

Contributing stable level~$\infty$ vertices have labels $1,2$ except for
$(1^{j+2},4)$ and $(1^{j+1},2,3)$ in genus zero,
$j\ge0$ \cite[Propositions~5.1--5.2]{MSPR}. For $(0,3)$ and $(1,1)$ use
$\sum(k_i-1)\equiv2g-2\bmod5$ and $\sum(2-k_i)\ge0$.
The sign in \eqref{eq:mixed} gives the Witten class
\cite[Theorem~5.6]{CLL}. Forgetting the root has degree $5^{2g-1}$,
so the FJRW class is $5^{1-g}$ times the signed pushforward
\cite[Definition~4.2.1]{FJR}.

\subsection{Local factors}\label{sec:sites}
The factors in \eqref{eq:sites} twist the three vertex theories in
\eqref{eq:three}. In Section~\ref{sec:degree} their constant terms
at levels $0$ and $\infty$ give the weights in \eqref{eq:top},
and the inverse pairings from \eqref{eq:mixedeta} give the edge factors.

In degree $l$ the $p$-field sign $(-1)^{5l+1-g}$ \cite{CLp},
\cite[Corollary~1.2.1]{CJW} cancels that of \eqref{eq:mixed}.
Write $\pi,\bbE,\eul_\lambda$ for the universal curve, Hodge
bundle and Euler class of weight $\lambda$. Counting flags in
$n$, the GW, point and signed $\LG$ factors before rescaling are
\cite[Proposition~3.5 and Theorem~4.9]{MSPR}
\begin{equation}\label{eq:sites}
 \frac{q^l}{\eul_{\ft}(R\pi_*\LL)},\qquad
 (-1)^{1-g}\frac{5\ft}{\eul_{5\ft}(\bbE)}
   \frac1{\eul_{-\ft}(R\pi_*\mathcal O)^5},\qquad
 \frac{s^{2-2g-n}}{\eul_{-\ft}(R\pi_*\LL^{-1})}.
\end{equation}
At $\ft=-1$ the pairing $\eta=\eta_{\CY}\oplus\eta_\pt\oplus\eta_{\LG}$ is
\begin{equation}\label{eq:mixedeta}
 \eta_{\CY}(F,G)=5[H^3]\frac{FG}{\ft+H},\quad
 \eta_\pt(\one_\pt,\one_\pt)=5,\quad
 \eta_{\LG}(\varphi_i,\varphi_j)=\frac{\delta_{i+j,3}}{5}.
\end{equation}

\section{The MSP ancestor classes}\label{sec:graph}

\subsection{Tails and chains}
Stabilize with all markings \cite[Section~3.1 and Appendix~B]{CGL}.
Chains give edges or legs. Unmarked tails at level $i$ sum to $T_i$.
With the twists \eqref{eq:sites} we obtain $\cV=\cV^\CY\oplus\cV^\pt\oplus\cV^\LG$,
\begin{equation}\label{eq:three}
 \cV^i_{g,n}(\boldsymbol\alpha)=
   \sum_{m\ge0}\frac1{m!}\,
   \st_*\big\langle\boldsymbol\alpha,T_i(\psi)^m
                    \big\rangle^{i,\mathrm{tw}}_{g,n+m}.
\end{equation}
Here $\st$ forgets fields and extra markings. Edges carry $q^d$ or
$r^\lambda$. On a $1\infty$ tail with free $\pt$ end, $\rho$ vanishes
at $\pt$ but not at the node. Hence
$\deg(\LL^{-5}\omega_{\log})=5\lambda-1>0$ and
$T_{\CY},T_\pt,T_{\LG}/s$ have positive order in $(q,s)$.

\begin{figure}[htbp]
\centering
\resizebox{.99\linewidth}{!}{\begin{tikzpicture}[x=1cm,y=1cm,>=stealth,
 site/.style={circle,draw=ink,fill=white,inner sep=0pt,minimum size=23pt},
 arm/.style={draw=ink!60,thin},pathline/.style={draw=sea,line width=1.15pt},
 every node/.style={font=\small}]
 \draw[pathline] (0,0)--(5.5,0);
 \draw[arm] (2.25,0)--(2.25,.77)--(1.8,1.18)
    (2.25,.77)--(2.78,1.17) (4.5,0)--(4.5,-.75)--(5,-1.03)
    (4.5,-.75)--(4,-1.03);
 \foreach \x/\y in {2.25/.77,1.8/1.18,2.78/1.17,4.5/-.75,5/-1.03,4/-1.03}
     \fill[ink!70] (\x,\y) circle (1.7pt);
 \foreach \x/\i in {0/\CY,2.25/\pt,4.5/\LG} \node[site] at (\x,0) {$\i$};
 \node[below] at (1.12,-.05) {$d$};
 \node[below] at (3.38,-.05) {$\lambda$};
 \node[right] at (5.5,0) {$\alpha$};
 \node[above] at (0,.34) {root};
 \draw[->,thick,ink] (6.55,0)--(8.45,0)
    node[midway,above,align=center,font=\footnotesize] {sum tails\\and chains};
 \draw[pathline] (9.35,0)--(10.45,0);
 \node[site] at (9.35,0) {$\CY$};
 \node[right] at (10.45,0) {$(R^{-1})_{\CY,\LG}(z)\alpha$};
\end{tikzpicture}}
\caption{The block $(R^{-1})_{\CY,\LG}$ sums all such chains
with their tails and converts the root cotangent to an ancestor.}\label{fig:path}
\end{figure}
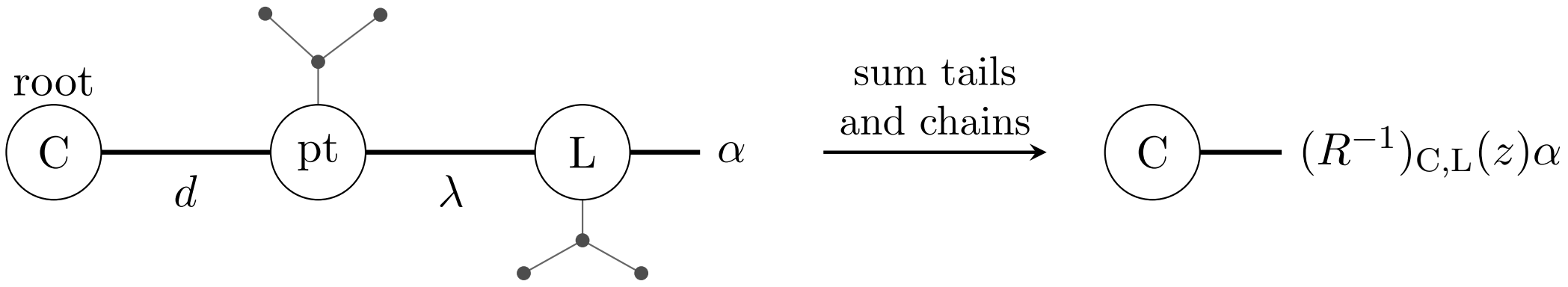

Omit the branches in Figure~\ref{fig:path} and take
$(d,\lambda,\alpha)=(1,2/5,\varphi_2)$. Including signs, cover degrees
and flag factors \cite[Proposition~3.5 and Lemmas~4.6--4.8]{MSPR} gives
$A_1^\CY=\prod_{j=1}^4(-5H+j(H-1))$ and
$A_{2/5}^\LG=-(5/2)/[(-5/2)(-5)]=-1/5$.
Before conversion the chain contributes
\begin{equation}\label{eq:example}
 q r^{2/5}\,
 \frac{A_1^{\CY}}{-1+H-z}\,
 \frac{5}{1-H-5/2}\,
 A_{2/5}^{\LG}\,\eta_{\LG}(\varphi_1,\varphi_2).
\end{equation}
Here $z$ is the root cotangent. At $H=z=0$ we get $-16q r^{2/5}/5$.

\subsection{The MSP \texorpdfstring{$S$- and $R$-matrices}{S- and R-matrices}}\label{sec:frames}
With the sign of \eqref{eq:mixed} and the coarse cotangent $\psi$, set as in \cite[Section~1.3]{CGL}
\begin{equation}\label{eq:actual}
 \eta\big((S^M(z)-I)v,\alpha\big)
   =\left\langle\frac{v}{z-\psi},\alpha\right\rangle^M_{0,2}.
\end{equation}
In each bidegree expand this rational function at $\infty$ in
\eqref{eq:actual} and at $0$ in \eqref{eq:inverseR}. For local dual bases $e_\mu,e^\mu$ set
\begin{equation}\label{eq:lower}
 S_T(z)c=c+\sum_{m,\mu}\frac{e^\mu}{m!}
 \left\langle\frac{c}{z-\psi},e_\mu,T(\psi)^m\right\rangle_{0,2+m}.
\end{equation}
Include all stable terms and put $S_T=\bigoplus_i S_{T_i}$.
The pure $S_{\CY},S_{\LG}$ use $\tau_{\CY},\tau_{\LG}$ and
\eqref{eq:physical}.

\begin{samepage}
\begin{remark}[Descendants and ancestors at level~$\infty$]
The divisor $\psi-\bpsi$ cuts off rational tails inside a vertex.
At a narrow node the twist splits \cite[Theorems~4.7--4.9]{CLL}.
At a broad node, $\sum_{i\in\mathrm{tail}}(k_i-1)\equiv4\bmod5$
excludes the exceptional lists in Section~\ref{sec:localization}.
After forgetting the $J$-markings, each rational side retains at
least four $J^2$-markings. The node persists, so the Witten class,
pulled back from a zero-cycle, restricts to zero before twisting
\cite[Theorem~4.10]{CLL}, \cite[proof of Lemma~5.6]{MSPR}.
Thus only narrow states enter the tail sums giving $S_{T_{\LG}}$
in \eqref{eq:lower} and $S_{\LG}$ in Section~\ref{sec:quant}.
Nonseparating nodes still require the full diagonal.
\end{remark}
\end{samepage}

Write $*$ for adjoint. Summing the chains, with the local two-point
term subtracted on edges, gives the leg and edge factors
(cf.~\cite[Sections~3.3--3.5]{CGL} for the $[0,1]$ theory)
\begin{equation}\label{eq:inverseR}
 \begin{aligned}
 R^{-1}(z)&=S_T(z)S^M(-z)^*,\\
 R^{-1}(z)&\in\operatorname{End}(\sH)[[z]],\qquad
 R(-z)^{-\transpose}\eta R^{-1}(z)=\eta ,
 \end{aligned}
\end{equation}
\begin{equation}\label{eq:edge}
 V_{R^{-1}}(z,w)=\frac{\eta^{-1}-R^{-1}(z)\eta^{-1}R(w)^{-\transpose}}{z+w}.
\end{equation}

\subsection{The \texorpdfstring{$R$}{R}-matrix action on systems of classes}\label{sec:action}
We define the left action
\[
 \mathcal G_\eta\times\mathcal S(\sH)\longrightarrow\mathcal S(\sH),
 \qquad (R,\Omega)\longmapsto R\Omega
\]
on the systems of symmetric classes of Section~\ref{sec:intro}.
For inputs $\boldsymbol\alpha=(\alpha_1,\ldots,\alpha_n)$ set
\[
 (R\Omega)_{g,n}(\boldsymbol\alpha)=
 \sum_{[\Gamma]}\frac{1}{|\operatorname{Aut}\Gamma|}
 (\iota_\Gamma)_*\,\operatorname{Cont}_\Gamma(R,\Omega,\boldsymbol\alpha),
\]
where $\Gamma$ runs over connected stable graphs of type $(g,n)$
and $\iota_\Gamma$ is the gluing map. As in
\cite[Definition~2.2]{PPZ}, place $\Omega_{g(v),n(v)}$ at each
vertex $v$, insert $R^{-1}(\bpsi_i)\alpha_i$ at leg $i$, and
contract the two inputs of each edge with
$V_{R^{-1}}(\bpsi',\bpsi'')$ from \eqref{eq:edge}.
The numerator in \eqref{eq:edge} vanishes at $w=-z$ by symplecticity.
Symmetry makes the contraction independent of the ordering of the
flags at each vertex. We use the Koszul sign convention for graded
spaces. If $n>0$, every vertex has at least one flag by connectedness.
Thus projection to $\mathcal S_+(\sH)$ commutes with the action.

Writing $R=K\widetilde R$ with $K=R(0)$ gives
$\widetilde R(0)=I$ and $V_{R^{-1}}=V_{\widetilde R^{-1}}$,
since $K$ is an isometry. The constant factor acts by $K^{-1}$
on the inputs. More generally, a symplectic series from
$(V_1,\eta_1)$ to $(V_2,\eta_2)$ induces a map
$\mathcal S(V_1)\to\mathcal S(V_2)$ by using $\eta_1^{-1}$ and
$\eta_2^{-1}$, in that order, in \eqref{eq:edge}
\cite[arXiv version, Section~2.3]{BCOV}.

For each $i=\CY,\pt,\LG$, the vertex class $\cV^i$ in
\eqref{eq:three} already includes the sum $T_i$ of unmarked tails
attached at level $i$ \cite[cf.\ Sections~3.2 and~3.4]{CGL}.
We apply no further translation \cite[cf.\ Definition~2.13]{PPZ}.
Combining these vertex classes with the leg and edge factors
\eqref{eq:inverseR}--\eqref{eq:edge} gives, for $R=R_{\mathrm{MSP}}$,
\begin{equation}\label{eq:loc}
 \boxed{\cA^M=R\cV=R\bigl(\cV^\CY\oplus\cV^\pt\oplus\cV^\LG\bigr)
             \quad\text{in }\mathcal S_+(\sH).}
\end{equation}

\proofstep{Composition}
In $R_1(R_2\Omega)$, replacing each vertex of the outer graph
by an inner graph gives a stable graph with edges of two colors
\cite[Proposition~2.4]{PPZ}. Contracting the inner edges recovers
the outer graph. Summing over colorings gives the usual automorphism
weights by orbit--stabilizer. The outer cotangent classes pull back
to the corresponding flags of the inner graphs. By the projection
formula each leg carries
$R_2^{-1}R_1^{-1}=(R_1R_2)^{-1}$. The two colors of an edge give
\[
 V_{R_2^{-1}R_1^{-1}}=V_{R_2^{-1}}+
 R_2^{-1}(z)V_{R_1^{-1}}R_2(w)^{-\transpose}.
\]
The successive gluing maps compose, and the vertex classes are
never pulled back along a boundary divisor. Thus no CohFT gluing
axiom is needed. Since $V_I=0$, the identity acts trivially.
We obtain the composition law and its application to \eqref{eq:loc}
\begin{equation}\label{eq:compose}
 R_1(R_2\Omega)=(R_1R_2)\Omega,\qquad
 \cV=R^{-1}\cA^M .
\end{equation}

\proofstep{Failure of nonseparating gluing}
To test the loop axiom, take the constant term in $q,s$ of
$\cV_{1,1}(\one_{\CY})$. On the irreducible boundary $H^0(\mathcal O)$
and $H^1(\mathcal O)$ of the nodal rational curve
cancel in the degree-zero twist. As in Section~\ref{sec:normalizations},
pullback gives $-200$ and contraction with $\eta^{-1}$ gives $4$.
For $\cA^M$ first insert $R(0)\one_{\CY}$. Only degree-zero
legs survive on $\M_{0,3}$, and $R(0)$ is an isometry, so the
same discrepancy remains.

\section{Analytic continuation of the MSP matrix}\label{sec:exchange}

\subsection{The loop for two-parameter MSP continuation}\label{sec:loop}
Start with generic $0<u<5^{-5}<u'$, $u$ small and $u'$ large.
Exchange the roots in the first quadrant with opposite constant
horizontal velocities and distinct heights at equal real parts.
The first arc crosses $\Re\log u=\log(5^{-5})$ at
$0<\Im\log u<2\pi$. Thus the arcs represent $\gamma_1$
of \cite[Section~4.3.4]{CIR} and its inverse.

The symmetric functions $-1/q=1/u+1/u'$ and $1/r=u+u'$
stay in the right half-plane. Hence $(q,r)$ traces a loop of
zero winding in each coordinate. Both $\log(-q)$ and $s=r^{1/5}$
return. With logarithms real initially, put
\[
 \sigma=\frac{u'-u}{u+u'},\qquad
 \Pi=\frac{1+\sigma}{2}=\frac{u'}{u+u'},\qquad
 \Phi=\sigma-1-\log\Pi .
\]
Then $\sigma^{\cont}=-\sigma$ and $(\log\Pi)^{\cont}=\log(1-\Pi)$
with no additive period. Thus
\[
 u=-q/\Pi\ \longmapsto\ u',\qquad
 t=s\Pi^{-1/5}=(u')^{-1/5}\ \longmapsto\ u^{-1/5}.
\]
On finitely many continuation charts the polar loci below and
the zeros of $I_0^\CY,I_0^\LG,I_{11}$ have real codimension at
least two. A small perturbation fixing the endpoints avoids them.

\subsection{The genus-zero comparison}\label{sec:comparison}
We first compare the descendant rows. Put $\Lambda=e^{H\log(-q)/z}$ and
\[
 u_{\CY}=-\Phi-120q,\qquad u_\pt=5^5q+r/5^5-120q,\qquad
 u_{\LG}=\Phi-120q .
\]
A circle denotes removal of the string factor. By \eqref{eq:inverseR},
\[
 \mathsf G_i^\circ=e^{u_i/z}[S^M(-z)^*]_i=M_i(R^{-1})_i,
 \qquad M_i=e^{u_i/z}S_{T_i}(z)^{-1}.
\]
The string flow $\dot T=-v_i+[T/z]_+$ takes $T_i$ to $T_i^\circ$
at time $u_i$, preserves stable ancestor classes and gives
$M_i=S_{T_i^\circ}(z)^{-1}$. Here $[\,\cdot\,]_+$ retains
nonnegative powers of $z$. The twisted vacua $v_i$ have constant
terms $\one_{\CY},\one_\pt,s\varphi_0$, respectively.

Use the decreasing filtration by total degree, with $\deg z=1$.
Write $[j]$ for the degree-$j$ part and $\Gr$ for the degree-preserving part. Set
\[
 c_{\CY}=\frac{I_0^{\CY}(u)}{\sqrt\sigma},\qquad
 c_{\LG}=\frac{I_0^{\LG}(t)}{\sqrt\sigma},\qquad
 \kappa=\frac{(\sigma^{-1/2})^{\cont}}{\sqrt5\,\sigma^{-1/2}}.
\]
As $u'$ passes above or below $u$, $\arg\sigma$ changes by $\pm\pi$,
respectively. Thus $\kappa=\mp\ii/\sqrt5$ and $\kappa^2=\ft/5$.

With $B_m(x)$ denoting the Bernoulli polynomials, put for $1\le k\le4$
\[
 \Delta(x)=\exp\!\left(\sum_{m\ge1}
 \frac{B_{m+1}(x)}{m(m+1)}z^m\right),\qquad
 \Delta_{\CY}=\Delta(H/z),\qquad
 \Delta_{\LG}\varphi_{k-1}=\frac{\varphi_{k-1}}{\Delta(k/5)} .
\]

\begin{proposition}\label{prop:exchange}
The map
\[
 A=\kappa\Lambda\Delta_{\CY}U(z)\Delta_{\LG}^{-1}
 \colon\sH_{\LG}((z))\longrightarrow\sH_{\CY}((z))
\]
is a filtered isomorphism with $\Gr A=\kappa\Lambda U(z)$.
The coefficients of $R^{-1}$ and $M_i$ are holomorphic near $q=s=0$
and continue meromorphically along the loop. The rows transform by
\begin{equation}\label{eq:match}
 (\mathsf G_{\CY}^\circ)^{\cont}=A\mathsf G_{\LG}^\circ,\qquad
 (\mathsf G_\pt^\circ)^{\cont}=\mathsf G_\pt^\circ,\qquad
 (\mathsf G_{\LG}^\circ)^{\cont}=-A^{-1}\mathsf G_{\CY}^\circ .
\end{equation}
The $M_i$ are filtered isomorphisms with
\begin{equation}\label{eq:grM}
 \Gr M_{\CY}=\Lambda S_{\CY}^{-1},\qquad M_\pt=I,\qquad \Gr M_{\LG}=S_{\LG}^{-1} .
\end{equation}
The translations $T_{\CY}^\circ,T_{\LG}^\circ$ start in degree one, with
\begin{equation}\label{eq:arms}
\begin{aligned}
 (T_{\CY}^\circ)_{[1]}&=(1-c_{\CY})z\one_{\CY}+c_{\CY}(\tau_{\CY}(u)-H\log(-q)),\\
 (T_{\LG}^\circ)_{[1]}&=(s-c_{\LG})z\one_{\LG}+c_{\LG}\tau_{\LG}(t).
\end{aligned}
\end{equation}
\end{proposition}

\noindent\emph{Idea of the proof.}
We continue one column by stationary phase. Differentiation
recovers the full matrix up to a single-valued change of basis.

\proofstep{The three rows}
Put $\mathcal I=-ze^{120q/z}f$ and determine $f$ by
\[
 (D_q-I)D_rf=qr f,\quad
 D_q=\operatorname{diag}(H,1,1)-zq\partial_q,\quad
 D_r=\operatorname{diag}(0,0,1)-zr\partial_r .
\]
Use the axis mirror theorems at $-z$ \cite[Theorem~1.1]{CGL},
\cite[Theorem~3.2.4]{Zhang}. At $r=0$ take \cite[(2.7)]{Gap}
without the exponential and $f_{\LG}=0$. At $q=0$ take
\cite[(5.4)]{Gap} divided by $-z$, with $t=s$ and $f_{\CY}=\one_{\CY}$.

For $X=\Pi e^v$ the centered phase is
\[
 P_\sigma(v)=X+qr/X-\log X-1-\Phi
             =\sigma(\cosh v-1)+\sinh v-v .
\]
Let $\ang{a}_{c,\sigma}$ denote stationary phase at $v=0$ for
$a(v)e^{-cP_\sigma(v)/z}\dd v$ with leading term $\sigma^{-1/2}a(0)$.
The two outer rows are
\[
 \mathcal I_{\CY}^\circ=\Lambda\Delta_{\CY}
       \ang{I^\CY(ue^{-v},-z)}_{-1,\sigma},\qquad
 \mathcal I_{\LG}^\circ=\Delta_{\LG}
       \ang{I^\LG(te^{-v/5},-z)}_{1,\sigma}.
\]
Stirling's formula gives
$\ang{e^{xv}}_{-1,1}^{-1}=\ang{e^{(1-x)v}}_{1,1}=\Delta(x)$,
and expanding $e^{-cqr/(zX)}$ gives the recursion.
Each order uses finitely many period derivatives. Since
$P_{-\sigma}(-v)=-P_\sigma(v)$, \eqref{eq:period} exchanges the
rows by $A$ and $-A^{-1}$. The sign follows from
$(\sqrt5\,\kappa)^2=-1$, and $\Gr A$ from $\Gr\Delta_i=I$.
For the point row, Stirling's formula gives
$\mathcal I_\pt^\circ/(-z)\in\C(q,r)[[z]]$, so it returns.

\proofstep{The tails}
After the divisor shift and division of the spin row by $s$,
the axis cones are fixed. For $K(x)=\Pi^x\ang{e^{xv}}_{c,\sigma}/
\ang{e^{xv}}_{c,1}$, absorbing $e^{xv}$ into the phase makes
$z\log K$ regular in $z,zx$. The tangency argument of
\cite[proof of Lemma~4.1.10]{CR} shows that $K(\partial_v)$ preserves
the cone conditions.

At finite nonzero poles the products obey the same first-edge rule
as $S^M(-z)^*$, including the full $01$ jet modulo $H^4$.
These principal parts,
the polynomial part $(-z\one_{\CY},-z\one_\pt,5s\varphi_0)$ of
$\mathcal I$ at infinity and the cones at zero determine the tree sum
recursively. The $\lambda=1/5$ term has order zero after division
by $s$, so we take the point row first.
The leading Gaussian term in $T_i^\circ=[\mathcal I_i^\circ]_++zv_i$
gives \eqref{eq:arms}. The two-point dimension bound gives the
filtration and, since $z\mid T_\pt^\circ$, $M_\pt=I$. Only
\eqref{eq:arms} and the rank terms of \eqref{eq:sites} contribute to
$\Gr M_i$, giving \eqref{eq:grM} by the divisor and dilaton equations.

\proofstep{A cyclic vector}
Set $\mathsf D=D_q+D_r$, $\delta=q\partial_q+r\partial_r$ and
$\mathsf F=(\mathsf D^j(\mathcal I/(-z)))_{j=0}^8$.
Since $\delta(u_{\CY}^{\cont}-u_{\LG})=2$ and $z\delta A=HA$,
the exchange intertwines the conjugated operators
$\mathsf D+\operatorname{diag}(\delta u_i)$ and holds for all columns of $\mathsf F^\circ$.
Dividing spin row $k$ by $s^k$ and setting $q=s=0$ gives Hermite
interpolation at $0$ (multiplicity four), $1$ and $2-kz/5$,
$1\le k\le4$, up to nonzero row factors. Thus $\mathsf F^\circ$ has full rank.

For $N=\bigoplus_i M_i^{-1}$, $S_T(-z)^*S_T(z)=I$ and \eqref{eq:inverseR} give
\[
 \mathsf F^\circ=\mathsf G^\circ\mathsf P,\qquad
 \mathsf P=S^M(z)\mathsf F=RN\mathsf F^\circ .
\]
The first-edge rule is preserved since $H-dw=1$ and $2-\lambda w=1$.
Opposite orientations cancel the finite nonzero poles of $\mathsf P$.
At zero $N,\mathsf F^\circ=O(z^{-3})$, and at infinity
$[q^a r^b]\mathsf F=O(z^{8-a-\lceil b\rceil})$.
Thus $\mathsf P$ is Laurent polynomial over $\C[q,s]$ by
Section~\ref{sec:finite}. Cancelling it gives \eqref{eq:match}.
Expanding $\mathsf F^\circ\mathsf P^{-1}$ at $z=0$ gives meromorphic
coefficients, holomorphic at the origin by the formal chain sums
and Weierstrass division. There $\mathsf G^\circ=I$, so the equations
$[z^{-\ell}](N\mathsf G^\circ)=0$, $1\le\ell\le3$, recover
$N=I+\sum_{j=1}^3N_jz^{-j}$ and hence $R^{-1}=N\mathsf G^\circ$.

\subsection{The exchange of levels}\label{sec:swap-proof}
\begin{proof}[Proof of Main Theorem~\ref{thm:swap}]
Inserting $\mathsf G_i^\circ=M_i(R^{-1})_i$ in \eqref{eq:match}
gives \eqref{eq:mainmatrix} with
\begin{equation}\label{eq:block}
 \mathsf X=(M_{\CY}^{\cont})^{-1}A M_{\LG},\qquad
 \mathsf Y=-(M_{\LG}^{\cont})^{-1}A^{-1}M_{\CY}.
\end{equation}
By \eqref{eq:inverseR}, $\mathsf M(0)$ is invertible. Reading $R^{\cont}\mathsf M=R$ by columns gives \eqref{eq:rowsmain}.

For $n>0$ every vertex has a flag. A stratum with $e$ edges has
dimension $3g-3+n-e$. Division by $z+w$ costs one order per edge,
so $\cV=R^{-1}\cA^M$ uses $R$ only through $z^{3g-3+n}$. Continue
this finite sum by Proposition~\ref{prop:exchange}. Since $\cA^M$
returns by Section~\ref{sec:finite}, \eqref{eq:compose} gives
\[
 \cV^{\cont}=(R^{\cont})^{-1}\cA^M
   =\big((R^{\cont})^{-1}R\big)\cV
   =\mathsf M\cV .\qedhere
\]
\end{proof}

\subsection{Insertions at level 0}\label{sec:gwinputs}
For $n>0$, $2g-2+n>0$ and $\alpha_i\in\sH_{\CY}$, the left side
of \eqref{eq:relative} is $(\cV^{\CY})^{\cont}_{g,n}$. On the
right every marked vertex lies at level~$\infty$ since
\[
 \mathsf M(\bpsi_i)^{-1}(\alpha_i,0,0)
              =(0,0,\mathsf X(\bpsi_i)^{-1}\alpha_i).
\]

\section{The ancestor correspondence}\label{sec:end}

\subsection{The edge contribution}\label{sec:propagate}
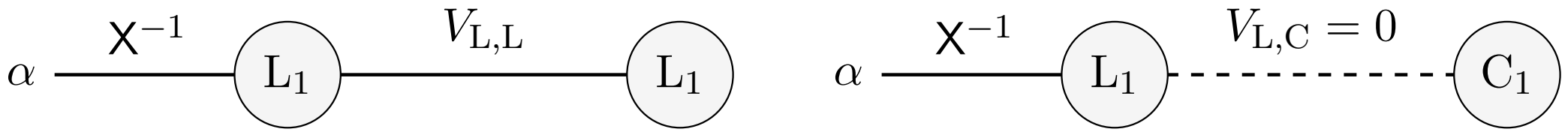
\begin{figure}[htbp]
\centering
\resizebox{.98\linewidth}{!}{\begin{tikzpicture}[x=1cm,y=1cm,
 site/.style={circle,draw=ink,fill=ink!4,minimum size=25pt,inner sep=1pt},
 every node/.style={font=\small}]
 \foreach \x/\j/\edge/\linestyle in
    {0/\LG/{V_{\LG,\LG}}/solid,6.85/\CY/{V_{\LG,\CY}=0}/dashed}{
   \begin{scope}[shift={(\x,0)}]
   \draw[thick,ink] (-.23,0) node[left] {$\alpha$} -- (1.70,0);
   \draw[thick,\linestyle] (1.70,0) -- (4.95,0);
   \node[above] at (.54,.025) {$\mathsf X^{-1}$};
   \node[above] at (3.325,.025) {$\edge$};
   \node[site] at (1.70,0) {$\LG_1$};
   \node[site] at (4.95,0) {$\j_1$};
   \end{scope}
 }
\end{tikzpicture}}
\caption{Two labellings of a genus-two graph with GW insertion
$\alpha$. The subscript $1$ gives the vertex genus.
Only the $\LG$--$\LG$ block of \eqref{eq:edgeprop} contributes.}
\label{fig:propagate}
\end{figure}

At both ends in \eqref{eq:edge}, $\mathsf M^{-1}$ exchanges the CY
and LG blocks and fixes the point block. The point terms cancel, giving
\begin{equation}\label{eq:edgeprop}
 \begin{aligned}
 V_{\mathsf M^{-1}}&=\operatorname{diag}(V_{\CY,\CY},0,V_{\LG,\LG}),\\
 V_{\LG,\LG}(z,w)&=
 \frac{\eta_{\LG}^{-1}-\mathsf X(z)^{-1}\eta_{\CY}^{-1}\mathsf X(w)^{-\transpose}}{z+w}.
 \end{aligned}
\end{equation}
By \eqref{eq:three} and \eqref{eq:edgeprop}, adjacent vertices have
the same level (Figure~\ref{fig:propagate}). For $n>0$ with inputs
in $\sH_{\CY}$, every marked vertex lies at level~$\infty$
(Section~\ref{sec:gwinputs}). Connectedness forces every vertex to lie
at level~$\infty$, so \eqref{eq:relative} becomes
\begin{equation}\label{eq:spinonly}
 \boxed{\displaystyle
   (\cV^{\CY})^{\cont}_{g,n}=(\mathsf X\cV^{\LG})_{g,n}.}
\end{equation}

\subsection{The pure degree}\label{sec:degree}
Both pure theories have virtual dimension $n$. Set
$D_{\mathrm{in}}=\sum_i\deg_\C\alpha_i$, with $\deg z=1$.
Write $[\,\cdot\,]_{\mathrm{top}}$ for the part of dimension
$n-D_{\mathrm{in}}$ on $\M_{g,n}$, or codimension $3g-3+D_{\mathrm{in}}$.
In this degree \eqref{eq:global} below selects the constant terms
of the inverse Euler classes and the degree-one terms of the tails.
Up to scalars these give the primary shifts at the mirror points.

Evaluate the $S$-matrices there and put
\[
 R_{\mathrm{CL}}=S_{\CY}^{\cont} U S_{\LG}^{-1},\qquad
 \kappa=\frac{(\sigma^{-1/2})^{\cont}}{\sqrt5\,\sigma^{-1/2}}
       =\pm\frac{\ii}{\sqrt5},\qquad
 \sigma=\sqrt{1+4qr}\sim1 .
\]
Dividing the degree-preserving part of $\mathsf X$ by $\kappa$
recovers $R_{\mathrm{CL}}$ from the genus-zero MSP chains.
In the notation of Section~\ref{sec:comparison}, we have
\begin{equation}\label{eq:K}
 \begin{aligned}
 \Gr\mathsf X&=\kappa R_{\mathrm{CL}},&
 \Gr(\mathsf X^{-1})&=\kappa^{-1}R_{\mathrm{CL}}^{-1},\\
 c_{\CY}^{\cont}&=\kappa\xi c_{\LG},&
 R_{\mathrm{CL}}(z)\one_{\LG}&=\xi\one_{\CY}.
 \end{aligned}
\end{equation}
Indeed, $\Lambda^{\cont}=\Lambda$, so the three factors of $\mathsf X$
in \eqref{eq:block} have graded parts $S_{\CY}^{\cont}\Lambda^{-1}$, $\kappa\Lambda U$ and
$S_{\LG}^{-1}$ by Proposition~\ref{prop:exchange}.
The multiplier $\sqrt5\,\kappa$ of $\sigma^{-1/2}$ and the unit period
ratio $\xi/\sqrt5$ in \eqref{eq:period}--\eqref{eq:fullU} give $c_{\CY}^{\cont}/c_{\LG}=\kappa\xi$.
The unit identity follows from \eqref{eq:fullU} by the string equation
$J_{\tau_i}(-z)=-z S_i(z)^{-1}\one_i$.

By \eqref{eq:inverseR}, the $\LG$ block of
$\mathsf M(-z)^\transpose\eta\mathsf M(z)=\eta$ gives
$\mathsf X(-z)^\transpose\eta_{\CY}\mathsf X(z)=g_{\LG}/5$.
On inputs of total degree $3+k$, only the degree-preserving parts
of $\mathsf X$ and the term $g_{\CY}/\ft$ of $\eta_{\CY}$ contribute
to the coefficient of $z^k$. Thus
\[
 \frac{\kappa^2}{\ft}\,
 R_{\mathrm{CL}}(-z)^\transpose g_{\CY}R_{\mathrm{CL}}(z)
 =\frac15 g_{\LG}.
\]
Since $\kappa^2=\ft/5$, $R_{\mathrm{CL}}$ is symplectic.
So is $U$ by symplecticity of the two $S$-matrices.
The degree-preserving series $R_{\mathrm{CL}}^{\pm1}$ are polynomials
of degree at most three by \eqref{eq:states}.

For $i=\CY,\LG$, let $\cA^i$ be the primary shift of the full CohFT
$\Omega^i$ by $\tau_i$
\cite[arXiv version, Example~2.2 and Definition~2.3]{BCOV},
\cite[Theorem~4.2.2]{FJR}. With $\Omega^i_{g,n,l}=[Q^l]\Omega^i_{g,n}$,
\[
 \cA^i_{g,n}(v_1,\ldots,v_n)=
 \sum_{l,m\ge0}\frac{Q^l}{m!}\,
 (\pi_m)_*\Omega^i_{g,n+m,l}(v_1,\ldots,v_n,\tau_i^{\otimes m}),
\]
where $\pi_m$ forgets the last $m$ markings. An input $z^kv_j$
inserts $\bpsi_j^k$ after pushforward. The GW divisor equation
absorbs $\tau_{\CY}=H\log\mathrm Q$ at $Q=1$ into the weight
$\mathrm Q^l$. In FJRW theory $l=0$ and the pairing is $g_{\LG}$
of \eqref{eq:physical}. We use ordinary inputs until
Section~\ref{sec:primitive}.

\begin{theorem}[Stable ancestors]\label{thm:stable}
For $2g-2+n>0$ we have on $\M_{g,n}$
\begin{equation}\label{eq:stable}
 \boxed{\displaystyle
   \xi^{2-2g-n}(\cA^{\CY}_{g,n})^{\cont}
            =(R_{\mathrm{CL}}\cA^{\LG})_{g,n}.}
\end{equation}
In the edge tensor \eqref{eq:edge}, the two inverse pairings are
$g_{\LG}^{-1}$ and $g_{\CY}^{-1}$, respectively.
\end{theorem}

\begin{proof}
For $n>0$ we take the pure degree of \eqref{eq:spinonly}.

\proofstep{Vertices}
After the string flow in \eqref{eq:three}, the $m$ extra inputs from
$T_i^\circ$ have degrees $d_j\ge1$ by \eqref{eq:arms}.
Let $D_{\mathrm{in}}(v)$ denote the total degree of the $n_v$ retained
flags and $D_{\mathrm{out}}(v)$ the output dimension. For a term
of ordinary codimension $w$ in the inverse Euler class, the GW
dimension formula and the FJRW dimension axiom \cite[Theorem~4.1.8(1)]{FJR} give
\begin{equation}\label{eq:bound}
 D_{\mathrm{in}}(v)+D_{\mathrm{out}}(v)
 \le n_v-\sum_{j=1}^m(d_j-1)-w\le n_v .
\end{equation}
Equality requires $w=0$ and all $d_j=1$. For a vertex of type
$(g,n)$ put $\chi=2-2g-n$. Then
\begin{equation}\label{eq:top}
 [\cV^{\CY}_{g,n}]_{\mathrm{top}}=\ft^{g-1} c_{\CY}^{\chi}\cA^{\CY}_{g,n},
 \qquad
 [\cV^{\LG}_{g,n}]_{\mathrm{top}}=5^{g-1} c_{\LG}^{\chi}\cA^{\LG}_{g,n}.
\end{equation}
Indeed, the weights for $w=0$ are $\ft^{g-1}(-q)^l$ and
$5^{g-1}s^{\chi-m}$ by Section~\ref{sec:localization} and \eqref{eq:sites}.
Absorbing $s^{-1}$ into each $\LG$ tail makes the dilaton coefficient
in \eqref{eq:arms} equal to $1-c$, where $c=c_{\CY}$ or $c_{\LG}/s$.
With $k$ extra primaries the dilaton sum gives $c^{\chi-k}$
\cite[arXiv version, (3.14)]{CGL}. The primaries supply $c^k$,
leaving $c_{\CY}^\chi$ or $s^\chi(c_{\LG}/s)^\chi=c_{\LG}^\chi$.
The GW divisor equation gives
$(-q)^l e^{l(\log\mathrm Q-\log(-q))}=\mathrm Q^l$.

\proofstep{Convergence and continuation}
Only finitely many coefficients of $R$ enter \eqref{eq:compose}
for fixed $(g,n)$. By Section~\ref{sec:finite} and
Proposition~\ref{prop:exchange}, $\cV_{g,n}$ takes values in
$H^*(\M_{g,n})\otimes\C\{q,s\}[s^{-1}]$ and continues
meromorphically along the loop. By \eqref{eq:top},
$[\cV^\CY_{g,n}]_{\mathrm{top}}$ and
$s^{-\chi}[\cV^\LG_{g,n}]_{\mathrm{top}}$ are regular at $s=0$.
As $c_{\CY}$ and $c_{\LG}/s$ are units, we may divide out the remaining
scalars. Restriction to $s=0$ gives the GW germ in $u=-q$ and
restriction to $q=0$ the FJRW germ in $t=s$.

Off the axes and the diagonal, $u,u'$ are local coordinates.
The identities $\partial_{u'}\cA^{\CY}=0$ and $\partial_u\cA^{\LG}=0$
persist on overlapping charts, giving continuation along the two
projected paths.

\proofstep{Legs and edges}
The inverse pairings in \eqref{eq:mixedeta} start in degree three
with $\ft g_{\CY}^{-1}$ and $5g_{\LG}^{-1}$. Since $\mathsf X^{-1}$
is filtered, each leg raises degree by $a_i\ge0$, and division by
$z+w$ in \eqref{eq:edgeprop} leaves degree $e_j\ge2$ at each edge.
Gluing is finite, so $D_{\mathrm{out}}=\sum_v D_{\mathrm{out}}(v)$.
Summing \eqref{eq:bound} and using $\sum_v n_v=n+2|E|$ gives
\begin{equation}\label{eq:global}
 D_{\mathrm{in}}+D_{\mathrm{out}}\le
 n-\sum_i a_i-\sum_j(e_j-2)\le n .
\end{equation}
The pure degree forces equality at every vertex, $a_i=0$ and
$e_j=2$. Each leg contributes $\kappa^{-1}R_{\mathrm{CL}}^{-1}$
by \eqref{eq:K}. Since $\kappa^2=\ft/5$, each edge contributes
\[
 [V_{\LG,\LG}]_{[2]}=
 5\,\frac{g_{\LG}^{-1}-R_{\mathrm{CL}}^{-1}(z)g_{\CY}^{-1}R_{\mathrm{CL}}(w)^{-\transpose}}{z+w}
 =5V_{R_{\mathrm{CL}}^{-1}} .
\]
For a connected graph with edge set $E$,
\[
 \sum_v(g_v-1)+|E|=g-1,\qquad
 \sum_v(2-2g_v-n_v)=\chi .
\]
The product of the scalar factors is therefore independent of the
graph. By \eqref{eq:K} and \eqref{eq:top}, the ratio of the CY and
LG scalars in \eqref{eq:spinonly} is
\[
 \frac{\ft^{g-1}(c_{\CY}^{\cont})^\chi}
 {5^{g-1}\kappa^{-n}c_{\LG}^\chi}
 =\left(\frac{c_{\CY}^{\cont}}{\kappa c_{\LG}}\right)^\chi
 =\xi^\chi ,
\]
which proves \eqref{eq:stable} for $n>0$.

\proofstep{Unmarked curves}
Pullback along the map forgetting the unit commutes with
$(\pi_m)_*$ \cite[Lemma~2.11]{PPZ}, so primary shifts preserve
the flat unit. For $g\ge2$ insert $\xi z\one_{\CY}$ in the
one-point identity and forget the marking. Its $\LG$ leg is
$z\one_{\LG}$ by \eqref{eq:K}. The new cotangent class vanishes
on $\M_{0,3}$, eliminating destabilized vertices and boundary
corrections to the old cotangent classes. The dilaton factors
$2g_v-2+n_v$ use the original valences. By orbit--stabilizer
their weighted sum for each unmarked graph $\Gamma$ is
$(2g-2)/|\operatorname{Aut}\Gamma|$. Cancelling $2g-2$ gives
\eqref{eq:stable} and continuation for $n=0$.

\proofstep{Regularity at the Landau--Ginzburg point}
By \eqref{eq:lower} and \eqref{eq:grM}, $S_{\LG}$ is regular at $t=0$
with value $I$. Order the bases by increasing degree.
At $z=-1$, $US_{\LG}^{-1}=(S_{\CY}^{\cont})^{-1}R_{\mathrm{CL}}$
is the factorization into lower unitriangular and upper triangular matrices.
Put $h=e^{-2\pi\ii H}-1$ and $x_k=(e^{2\pi\ii k/5}-1)^{-1}$.
Up to nonzero column scalars and a common unit, the columns of
$U(-1)$ in \eqref{eq:U} are $\sum_{j=0}^3 x_k^j h^j$.
Since $h=-2\pi\ii H+O(H^2)$ and the $x_k$ are distinct, the
Vandermonde formula gives nonzero leading principal minors.
Both triangular factors therefore extend holomorphically to $t=0$.
Homogeneity restores the factor $(-z)^{j-i}$ in entry $(i,j)$.
The first pivot is $\xi(0)\ne0$ by \eqref{eq:K}, so
\eqref{eq:stable} gives regular GW germs.
\end{proof}

\section{The descendant correspondence}\label{sec:quant}

We show that the stable graphs in $\log(\widehat U\cD_{\LG})$
at \eqref{eq:centers} are precisely those of \eqref{eq:stable}.
The factorization $R_{\mathrm{CL}}=S_{\CY}^{\cont}US_{\LG}^{-1}$
identifies their legs and edges, and \eqref{eq:K} matches the dilaton shifts.

\subsection{Quantization of \texorpdfstring{$U$}{U}}
Use Darboux coordinates $(\qv,\pv)$ for the polarization of
Section~\ref{sec:meaning}. In the dual modes
$e_\alpha z^j,e^\alpha(-z)^{-j-1}$ write
\[
 U=\begin{pmatrix}A&U_{\qv\pv}\\ U_{\pv\qv}&U_{\pv\pv}\end{pmatrix},
 \qquad \mathcal P=-A^{-1}U_{\qv\pv}.
\]
By homogeneity only the six pairs with $\deg_\C e_\alpha+j\le2$
enter the off-diagonal blocks. At $t=0$, $S_{\LG}=I$, so
$U=(S_{\CY}^{\cont})^{-1}R_{\mathrm{CL}}$ is in Birkhoff order
and $A$ is invertible. Quantizing the two triangular factors,
with the constant isometry $[z^0]R_{\mathrm{CL}}$ acting first,
gives \cite[Propositions~5.3 and~7.3]{Giv}, \cite[Theorem~3.1]{GR}
\begin{equation}\label{eq:heat}
 (\widehat U\cD_{\LG})(\qv_{\CY})\doteq
 e^{\ang{U_{\pv\qv}A^{-1}\qv_{\CY},\qv_{\CY}}/(2\hbar)}
 \left.
 \exp\!\big(\tfrac{\hbar}{2}\mathcal P(\partial,\partial)\big)
 \cD_{\LG}(\qv)\right|_{\qv=A^{-1}\qv_{\CY}}.
\end{equation}
Here $\doteq$ allows only the constant scalar fixed by \eqref{eq:scaled}.

\subsection{The stable terms}\label{sec:stableterms}
Put $\qv_*=\qv_{\LG}^*$, $\pv_*=\dd F_0^{\LG}(\qv_*)$ and
$H_*=\dd^2F_0^{\LG}(\qv_*)$. By \eqref{eq:fullU},
$\qv_{\CY}^*=A\qv_*+U_{\qv\pv}\pv_*$, with $\pv_*(0)=H_*(0)=0$
by stability. Give $t$ and the Taylor variables weight one and
$\hbar$ weight two. Each vertex has weight at least $2g_v-2+n_v>0$.
The heat operator preserves weight and uses only six modes,
so each coefficient is a finite sum.

\proofstep{Trees and chains}
The quadratic prefactor affects only unstable terms.
Taking the logarithm in \eqref{eq:heat} gives connected graphs of weight
$1/|\operatorname{Aut}\Gamma|$ \cite[Section~3.1]{GR}.
Summing rooted rational trees at each flag gives
\begin{equation}\label{eq:treequant}
 \qv=A^{-1}\qv_{\CY}+\mathcal P\pv,\qquad
 \pv=\dd F_0^{\LG}(\qv),\qquad
 \qv_{\CY}=A\qv+U_{\qv\pv}\pv .
\end{equation}
At the centers the solution is $\qv_*$, and the linearization
$\mathcal T=A+U_{\qv\pv}H_*$ is invertible near $t=0$.
Differentiation gives $\mathcal T^{-1}c$ on a leg in direction $c$.
Each bivalent rational vertex contributes $H_*$, so a chain sums to
$(I-\mathcal P H_*)^{-1}\mathcal P=-\mathcal T^{-1}U_{\qv\pv}$.

\proofstep{Ancestor inputs}
Write $B_{\LG}=(S_{\LG})_{\qv\qv}$ and
$B_{\CY}=(S_{\CY}^{\cont})_{\qv\qv}$.
The ancestor--descendant formula \cite[Theorem~5.1]{Giv}
replaces the input $f$ at each flag by $B_i f$.
Indeed, $\psi-\bpsi$ cuts off the rational tails in \eqref{eq:lower},
and separating gluing \cite[Theorem~4.2.2]{FJR} restricts to
narrow states by Section~\ref{sec:normalizations}.
The two-point recursion identifies $S_{\LG}^{-1}\sH_{\LG}[z]$
with the graph of $H_*$. By symplecticity the upper row of
$S_{\CY}^{\cont}US_{\LG}^{-1}$ is
\[
 (R_{\mathrm{CL},\qv\qv},R_{\mathrm{CL},\qv\pv})
 =B_{\CY}(\mathcal T B_{\LG}^{-1},U_{\qv\pv}B_{\LG}^{\transpose}).
\]
Consequently the leg and edge of the remaining stable graph are
\begin{equation}\label{eq:legsquant}
 \begin{aligned}
 B_{\LG}\mathcal T^{-1}c&=R_{\mathrm{CL},\qv\qv}^{-1}B_{\CY}c,\\
 -B_{\LG}\mathcal T^{-1}U_{\qv\pv}B_{\LG}^{\transpose}
 &=-R_{\mathrm{CL},\qv\qv}^{-1}R_{\mathrm{CL},\qv\pv}
   =V_{R_{\mathrm{CL}}^{-1}} .
 \end{aligned}
\end{equation}
The last equality is the symplectic propagator formula
\eqref{eq:edge} in the chosen dual modes.
For $2g-2+n>0$, summing the graphs and applying \eqref{eq:stable}
with inputs $B_{\CY}c_j$ gives
\[
 \left.\partial_{c_1}\cdots\partial_{c_n}
 [\hbar^{g-1}]\log(\widehat U\cD_{\LG})\right|_{\qv_{\CY}^*}
 =\partial_{c_1}\cdots\partial_{c_n}(F_g^{\CY})^{\cont}(\qv_{\CY}^*).
\]
The rescaled GW center contributes $\xi^{2-2g-n}$ by the dilaton
equation, also for $n=0$ and $g\ge2$.

\subsection{Genus zero and one}\label{sec:vacuum}
\emph{The Chiodo--Ruan correspondence.}
Let $G=[\hbar^{-1}]\log(\widehat U\cD_{\LG})$.
Differentiating the tree sum in \eqref{eq:heat} marks one leg.
By \eqref{eq:treequant} and symplecticity,
\[
 \dd G=U_{\pv\qv}A^{-1}\qv_{\CY}+A^{-\transpose}\pv
       =U_{\pv\qv}\qv+U_{\pv\pv}\pv.
\]
Thus $\operatorname{graph}(\dd G)=U\mathcal L_{\LG}$.
At \eqref{eq:centers} the gradients of $G$ and $(F_0^\CY)^{\cont}$
agree by \eqref{eq:fullU}. The two-point recursion gives tangent
spaces $S_i^{-1}\sH_i[z]$, unchanged by dilation. Since
$R_{\mathrm{CL}}^{\pm1}$ are polynomial,
$US_{\LG}^{-1}\sH_{\LG}[z]=(S_{\CY}^{\cont})^{-1}\sH_{\CY}[z]$,
so the Hessians agree. Section~\ref{sec:stableterms} gives all higher derivatives.
Both potentials are homogeneous of degree two by the dilaton
equation and the tree expansion. Hence $G=(F_0^\CY)^{\cont}$
and $U\mathcal L_{\LG}=\mathcal L_{\CY}^{\cont}$.

\proofstep{The genus-one constant}
By the one-point identity the genus-one difference is constant
along \eqref{eq:centers}. Summing trees leaves one genus-one vertex
or a cycle of rational vertices. An $m$-cycle has weight $1/(2m)$
by dihedral symmetry, so the genus-one term in the logarithm of the
right side of \eqref{eq:heat} at $\qv_{\CY}^*$ is
$F_1^{\LG}(\qv_*)-\tfrac12\log\det(I-\mathcal P H_*)$.
At $t=0$ the FJRW vacuum and $H_*$ vanish, and we take $\log\det I=0$.

Adding the degree-zero term
$-\tfrac1{24}(\int_Y Hc_2(TY))\log\mathrm Q=-\tfrac{25}{12}\log\mathrm Q$
to the MSP series \cite[arXiv version, (32)]{GenusOne} gives
Zinger's formula \cite[Theorem~2.4]{GR},
\[
 F_1^{\CY}(-z\one_{\CY}+\tau_{\CY})=
 -\frac{25}{12}\log u-\frac{31}{3}\log I_0
 -\frac1{12}\log(1-5^5u)-\frac12\log I_{11}.
\]
Continue the real logarithms from small positive $u$.
By \eqref{eq:period} and the first two nonzero leading minors of
$U(-1)$ (Section~\ref{sec:degree}), $I_0^{\cont}$ and
$I_{11}^{\cont}=-\tfrac t5\partial_t(I_1^\CY/I_0^\CY)^{\cont}$
vanish simply at $t=0$. The orders $-5,1,-5,1$ cancel the $\log t$ terms.
Since $\arg\xi(0)=\pi/5$ by \eqref{eq:U}, take the principal branch
of $\log\xi$. By \eqref{eq:natural} the right side of \eqref{eq:scaled} is
\[
 \lim_{t\to0}\left[
 (F_1^{\CY})^{\cont}(-z\one_{\CY}+\tau_{\CY}^{\cont})-d_1\log\xi
 \right].
\]
Here $24d_1=4-204$ is the supertrace of Section~\ref{sec:normalizations}.
Exponentiating gives the scalar in \eqref{eq:heat}. The genus-one
difference thus vanishes at $t=0$ and along the path. We obtain
\[
 \boxed{\cD_{\CY}^{\cont}=\widehat{\UU_{\LG}}\cD_{\LG}} .
\]
For fixed stable $(g,n)$ only finitely many ancestor powers occur,
and \eqref{eq:legsquant} is regular at $t=0$. This proves Main
Theorem~\ref{thm:main} coefficientwise.

\subsection{Primitive insertions}\label{sec:primitive}
Only the genus-zero three-point pairing is new.

\begin{lemma}\label{lem:primitive}
Let $W_N=\sum_{i=1}^N X_i^N$, $Y_N=(W_N=0)\subset\Proj^{N-1}$,
$G=\langle e^{2\pi\ii/N}\id\rangle$ and $d=N-2\ge3$.
In the GW theory of $Y_N$ and the FJRW theory of $(W_N,G)$,
the primitive spaces are $H^d_{\mathrm{prim}}(Y_N)$ and the broad
identity sector, respectively. On homogeneous basis inputs, all
stable primary classes with a primitive insertion vanish except,
up to graded symmetry, for
\[
 \Omega_{0,n}(\alpha,\beta,\one,\ldots,\one)
   =(\alpha,\beta)\,1_{\M_{0,n}}
 \qquad(\alpha,\beta\ \text{primitive}).
\]
\end{lemma}
\begin{proof}
The coarse quotient of $Y_N$ by $\Gamma=\mu_N^N$ is a hyperplane
via $[X_i]\mapsto[X_i^N]$. Neither primitive space has
$\Gamma$-invariants \cite[arXiv version, (29)]{State}. Averaging
therefore kills a single primitive input by GW functoriality and
\cite[Theorem~4.1.8(10)]{FJR}.

With at least two primitive inputs, forget units
\cite[Theorem~4.2.2]{FJR}. Unless the three-point pairing remains,
each degree is at least one and two are $d/2$. Hence by
\cite[Theorem~4.1.8(1)]{FJR},
\begin{equation}\label{eq:primitive}
 D_{\mathrm{in}}\ge n-2+d> n+(d-3)(1-g)=\operatorname{vdim}.
 \qedhere
\end{equation}
\end{proof}

\begin{corollary}[Full quintic LG/CY]\label{cor:full}
Extend $\UU_{\LG}$ by any constant isometry $\iota_{\LG}$ from the
primitive FJRW space to $H^3(Y)$. Then \eqref{eq:mainstd} holds for
the full theories with the same lift.
\end{corollary}
\begin{proof}
Both primitive spaces have dimension $204$, degree $3/2$ and
alternating pairings. Extending $R_{\mathrm{CL}}$ by the constant
$\iota_{\LG}$ gives zero primitive edge tensor.
The prefactor in \eqref{eq:stable} and the unit identity
\eqref{eq:K} give both sides the flat unit $\xi\one_{\CY}$
\cite[arXiv version, Theorem~2.7(1)]{BCOV}.
Thus the triple $(\alpha,\beta,\one_{\CY})$ gives
$\xi^{-1}g_{\CY}(\alpha,\beta)$ on both sides.
Without units, a primitive input forces $D_{\mathrm{in}}>n$.
Shifts and legs preserve the bound and each edge adds two, so
$D_{\mathrm{in}}+2|E|>\sum_v n_v$ on every graph. This proves \eqref{eq:stable}.

At the ordinary centers one odd input vanishes by parity.
Two odd inputs and $m$ shifts have degree $3+m>2+m$ in genus zero.
Thus the $S$-matrices restrict to the identity and the Hessians
to zero on odd states. Since $\iota_{\LG}$ acts by substitution
in \eqref{eq:heat}, \eqref{eq:legsquant} with Koszul signs gives
the descendant and cone identities.
\end{proof}

\clearpage

\part*{Part II. Weighted Fermat hypersurfaces}
\section{The correspondence for diagonal quotients}\label{sec:weighted}

Return to $\Y=[Y/(G/\langle J\rangle)]$ of Main Theorem~\ref{thm:weighted}.
Here $D=\sum_i a_i$ and $l_i=D/a_i\in\Z_{\ge3}$ for every $i$.
In Part~II we state four results for the weighted case without proof,
following the five steps of Part~I. For weighted hypersurfaces, we
compare periods and exchange levels separately on each coset of
$\langle J\rangle$. We take the pure degree before using connectedness.
Chains from a primitive marking to a vertex can contribute in the
pure degree. Summing these contributions determines the primitive
block of $\UU_{\LG}$.

\subsection{Sectors and pairings}\label{sec:wsectors}
Put $d_Y=N-2$, $h_0=|G|/D$ and
$\omega=\sqrt{(-1)^{N-1}|G|}$, with the principal square root.
For $x\in G$ write
$x_i=e^{2\pi\ii\theta_i(x)}$, $0\le\theta_i(x)<1$, and set
\[
 I_x=\{i:x_i=1\},\qquad h_x=|I_x|,\qquad A_x=\sum_i\theta_i(x).
\]
The ordinary states are even. With $H=c_1(\mathcal O(1))$,
we list their pairings with the inverse sector, taking
complementary powers of $H$ in phase $\CY$.
\[
\renewcommand{\arraystretch}{1.2}
\begin{array}{@{}lccc@{}}
 \text{sector}&\text{basis}&\deg_\C&\text{pairing}\\ \hline
 \CY,\ h_x\ge2&H^j\one_x,\ 0\le j\le h_x-2&A_x+j&
     D/(h_0\prod_{i\in I_x}a_i)\\
 \LG,\ h_x=0&e_x&A_x-1&1
\end{array}
\]
On each coset of $\langle J\rangle$ the ages satisfy $A_x-A_{J^{-1}x}=1-h_x$.
Break each change into steps of size one. A step from $a$ to
$a+1$ gives one $\LG$ state of degree $a$. The reverse step gives
one $\CY$ state of that degree. Since the list is cyclic, the
graded ranks agree.

For $h_x\ge2$ let $Y_x$ be the hypersurface on the coordinates
in $I_x$. Write $P_x$ for its $G$-invariant primitive middle
cohomology, taking the orthogonal complement of the constant
in dimension zero. Use a copy of $P_x$ for the algebraic $\LG$ sector.
On both sides the degree is $A_x+(h_x-2)/2$ and the parity
is $h_x\bmod 2$ \cite[arXiv version, (29)]{State}. On $P_x\otimes P_{x^{-1}}$
the GW pairing $\eta_x$ is the intersection form of the quotient
stack $[Y_x/(G/\langle J\rangle)]$.
The algebraic $\LG$ pairing is $(-1)^{h_x-1}|G|\,\eta_x$.
All other pairings vanish. Sectors with $h_x=1$ have no states.

\proofstep{A quintic quotient}
Take $x=(\zeta,\zeta,\zeta^3,1,1)$ with $\zeta=e^{2\pi\ii/5}$
and $G=\langle J,x\rangle$. On the five points $X_1=X_2=X_3=0$
of the quintic, $\alpha=(1,-1,0,0,0)$ is primitive in both the
$x$ and $x^2$ sectors. Since $x\cdot x^2\cdot x^2=1$, each point
supports one constant map with these monodromies and
automorphism group $\mu_5$. The tangent weights are
$(1,1,3)/5$ at the first marking and $(2,2,1)/5$ at the
others. Each tangent summand pushes forward to
$\mathcal O_{\Proj^1}(-1)$ on the coarse curve, so there is no obstruction and
\[
 \ang{\alpha_x,\alpha_{x^2},\one_{x^2}}^{\Y}_{0,3,0}
 =\tfrac15\sum_{j=1}^5\alpha_j^2=\tfrac25 .
\]
Here $\one_{x^2}$ has degree one, so no flat unit occurs in this triple.

\subsection{The periods and the transformation}\label{sec:wperiod}
Start with $\log u$ real and follow the path of Main
Theorem~\ref{thm:weighted}. For the identity coset we have
\begin{equation}\label{eq:wperiods}
\begin{aligned}
 I^{\CY}(u,z)
 &=z u^{H/z}\sum_d u^d
 \frac{\prod_{j=1}^{Dd}(DH+jz)}
 {\prod_i\prod_{\substack{0<m\le a_i d\\ m\equiv a_i d}}(a_iH+mz)}
 \one_{J^{-Dd}},\\
 I^{\LG}(t,z)
 &=z\sum_\lambda t^{D\lambda}
 \frac{\prod_i\prod_{\substack{0<m<a_i\lambda\\m\equiv a_i\lambda}}(mz)}
 {(D\lambda-1)!\,z^{D\lambda-1}}\, e_{J^{D\lambda}} .
\end{aligned}
\end{equation}
Congruences are modulo one. Take $d\in D^{-1}\Z_{\ge0}$ with
$h_{J^{-Dd}}\ge2$ and $\lambda\in D^{-1}\Z_{>0}$ with $h_{J^{D\lambda}}=0$.
For $G=\langle J\rangle$ compare \cite[Section~4.3.1]{CIR} at zero equivariant
weight. In phase $\LG$ we replace $z$ by $-z$ and change the
overall sign in the narrow projection.

With units $\one_{\CY}=\one_{\id}$ and $\one_{\LG}=e_J$ put
$I_0^i=[z\one_i]I^i$ and $\tau_i=[z^0]I^i/I_0^i$.
Since $2/l_j<1$ for all $j$, $J^2$ is narrow of age two.
Thus $I^{\LG}=zt e_J+t^2e_{J^2}+O(t^3)$ and
$\tau_{\LG}=t e_{J^2}+O(t^2)$.

The ordinary map $U$ preserves cosets. In $c\langle J\rangle$ take
$x=J^{Df}c$, $y=J^{D\alpha}c$ with $h_x\ge2$, $h_y=0$, $0\le f<1$,
$0<\alpha\le1$ and $Df,D\alpha\in\Z$. The $x$ component of
$U(z)e_y$ is the expansion through $H^{h_x-2}$ of
\begin{equation}\label{eq:weightedU}
\begin{aligned}
 &-\frac{\omega}{D}(-z)^{A_y-1-A_x}e^{-\pi\ii A_y}
 \frac{\prod_i\Gamma(1-\theta_i(x)-a_iH/z)}
      {\Gamma(1-DH/z)\prod_i\Gamma(1-\theta_i(y))}\\
 &\hspace{32mm}{}\cdot
 \frac{\pi e^{\pi\ii(-H/z-f+\alpha)}}{\sin\pi(-H/z-f+\alpha)}\,\one_x .
\end{aligned}
\end{equation}
Since $\det J=1$, $A_y-A_x\in\Z$ even for $G\not\subset\mathrm{SL}_N$.
Changing $c$ shifts $f$ and $\alpha$ equally modulo one. Periodicity
in $\alpha-f$ makes \eqref{eq:weightedU} independent of the representative.
For the pairings of Section~\ref{sec:wsectors}, $U$ is symplectic and
\[
 U(z)I^{\LG}(t,-z)=\omega\,(I^{\CY})^{\cont}(u,-z),\qquad u=t^{-D}.
\]
For the quintic, $\omega=\sqrt5$ and $A_{J^k}=k$ for $1\le k\le4$,
so \eqref{eq:weightedU} reduces to \eqref{eq:U} by $-(-z)^{k-1}e^{-\pi\ii k}=z^{k-1}$.
In each coset, restricting $U(-1)$ to rows and columns of
degree $\le a$ gives an invertible matrix for every $a$.

Fix an isometry $Q_{\mathrm{an}}$ as in Theorem~\ref{thm:wbridge} from algebraic
$\LG$ to analytic FJRW coordinates. It fixes the narrow states.
The primitive block and the full map are
\begin{equation}\label{eq:weightedfull}
 \begin{aligned}
 R_{\mathrm{prim}}^{-1}\big|_{P_x}
   &=-\omega^{-1}e^{\pi\ii A_x}\id_{P_x},\\
 \UU_{\LG}&=(U\oplus R_{\mathrm{prim}})Q_{\mathrm{an}}^{-1}.
 \end{aligned}
\end{equation}
Since $A_x+A_{x^{-1}}=N-h_x$, the inverse primitive factors
multiply to $(-1)^{h_x-1}/|G|$, as required by the pairings.
The standard centers are
\begin{equation}\label{eq:wcenters}
 \xi=\frac{\omega\,(I_0^{\CY})^{\cont}(u)}{I_0^{\LG}(t)},\qquad
 \qv_{\LG}^*=-z e_J+\tau_{\LG},\qquad
 \qv_{\CY}^*=\xi(-z\one_{\CY}+\tau_{\CY}^{\cont}).
\end{equation}

\subsection{The MSP graph sum}\label{sec:wgraph}
Choose integers $m_i$ with $\sum_i a_i m_i=1$.
The character $\chi\colon G\to\mu_D$, $\chi(c)=\prod_i c_i^{m_i}$,
satisfies $\chi(J)=e^{2\pi\ii/D}$.
For ordinary insertions alone, take one point state per
$c\in\ker\chi$. Each sector $x$ has a unique label $(f,c)$ with
$x=J^{Df}c$, $0\le f<1$ and $Df\in\Z$.

With primitive insertions take one point state per $c\in G$.
The $D$ lifts of $x$ have distinct monodromies $\chi(c)$.
For $\alpha\in P_x$ use $(0,x)$ and evaluate at $[\zeta]\in Y_x$.
In local frames impose $\varphi_i=v^{a_i}\zeta_i$ for $i\in I_x$
with a common scalar $v$.
Relative to map flags carrying the phase $e^{\pi\ii A_x}$,
the restrictions to levels $0,1,\infty$ are
$(-e^{-\pi\ii A_x}\alpha,0,\alpha)$. In both conventions
multiply the ordinary $\CY$ basis at $(f,c)$ by $e^{-\pi\ii f}$.

A \emph{bridge} is a pair of orbits $0$--$1$--$\infty$ of equal
positive degree with zero smoothing weight at the middle node.
Contract each maximal connected union of outer vertices joined
by bridges, retaining genus and markings. Keep level~$1$ vertices
separate. Stabilize with all legs and sum unmarked trees to obtain
$\cV^+$. In Steps~1 and~2
the path series $R^{-1}$ acts on ordinary legs and defines all edges.
Primitive legs stay at their vertices.

Exchange the roots of \eqref{eq:roots} along the path of
Main Theorem~\ref{thm:weighted} and its inverse as in
Section~\ref{sec:loop}. Initially $\log q=\log(-q)+\pi\ii$
and $r^{1/D}>0$. Both $q^{1/D}$ and $r^{1/D}$ return, while the $\LG$
coordinate $(u')^{-1/D}$ continues to $u^{-1/D}$.

\begin{theorem}[Continuation of the MSP graph sum]\label{thm:wexchange}
For fixed insertions the weighted MSP ancestor class $\cA^M$
is a Laurent polynomial in $q^{1/D},r^{1/D}$. For a stable tuple
with at least one ordinary marking, \eqref{eq:loc} and
\eqref{eq:relative} become
\[
 \cA^M=R\cV^+,\qquad
 (\cV^+)^{\cont}=\mathsf M\cV^+ .
\]
On each ordinary block $c$ the block columns of $R$ satisfy
\eqref{eq:rowsmain}. Thus $\mathsf M=(R^{\cont})^{-1}R$ has the
block anti-diagonal form \eqref{eq:mainmatrix} and fixes
each point state. The outer blocks preserve the filtration by
total degree with $\deg z=1$. In the indicated $\CY$ basis,
\[
 \Gr\mathsf X=\kappa R_{\mathrm{CL}},\qquad
 \kappa=\pm\ii/\omega,\qquad R_{\mathrm{CL}}=S_{\CY}^{\cont} U S_{\LG}^{-1},
\]
where $(\sigma^{-1/2})^{\cont}=\kappa\omega\,\sigma^{-1/2}$
fixes the sign.
\end{theorem}

\subsection{Broad sectors and the degree bound}\label{sec:wbridge}
For irregular vanishing on the quintic and some weighted
threefolds see \cite[Theorem~1.2]{Van} and \cite[Theorem~4.5]{Lei}.

For an outer piece let $D_{\mathrm{in}}$ be the total degree of its $n$
retained flags, including cotangent powers, and $D_{\mathrm{out}}$ the
dimension of its cycle on $\M_{g,n}$. Put $\mathfrak d_{g,n}=n+(d_Y-3)(1-g)$.

\begin{theorem}[Broad contributions in the pure degree]\label{thm:wbridge}
Consider a stable connected outer piece with an ordinary flag.
After the string flow let $e$ count bridges and $u_0$ count
empty bivalent vertices and marked terminal ends. Then
\[
 D_{\mathrm{in}}+D_{\mathrm{out}}
       \le\mathfrak d_{g,n}-(e-u_0),\qquad e-u_0\ge0 .
\]
Suppressing the counted vertices and ends leaves $e-u_0$ bridges,
loops included. By coordinate rotation, a separating bridge with only
ordinary data on one side contributes zero after pushforward to
$\M_{g,n}$.
For ordinary inputs alone, surviving terms with $e>0$
have $e-u_0\ge1$, hence $D_{\mathrm{in}}+D_{\mathrm{out}}<\mathfrak d_{g,n}$.

If $D_{\mathrm{in}}+D_{\mathrm{out}}=\mathfrak d_{g,n}$, one central vertex carries all ordinary
flags. Each primitive leg reaches it with label $(0,x)$ along a
possibly empty chain of bridges of positive integral degrees.

For $\alpha\in P_x$ the chain sums, including the endpoint phases, are
\[
 C_x^*\alpha=-e^{-\pi\ii A_x}\sigma^{-1/2}\alpha
    \quad(\text{level }0),\qquad
 L_x^*\alpha=\sigma^{-1/2}\alpha\quad(\text{level }\infty).
\]
Continuing $\sigma^{-1/2}=(1+4qr)^{-1/4}$ gives the primitive leg in \eqref{eq:weightedfull},
\[
 \frac{\kappa L_x^*}{(C_x^*)^{\cont}}\,\alpha
   =-\omega^{-1}e^{\pi\ii A_x}\alpha=R_{\mathrm{prim}}^{-1}\alpha .
\]
There is a sector-preserving isometry $Q_{\mathrm{an}}$ fixing narrow
states. For every stable $(g,n)$ the pushforward to $\M_{g,n}$ of
the unframed algebraic $\LG$ class with sign $(-1)^{\sum_i\chi(\LL_i)}$
equals $|G|^{g-1}Q_{\mathrm{an}}^*\Omega^{\LG}_{g,n}$, where
$\LL_i$ is the root line for the $i$th variable.
\end{theorem}

For Steps~3 and~4 require at least one ordinary input and take all ordinary inputs in GW.
In \eqref{eq:edgeprop} the point terms cancel. The outer inverse
pairings start in degree $d_Y$, so
\[
 \deg V_{\mathsf M^{-1}}\ge d_Y-1,\qquad
 \sum_v\mathfrak d_{g_v,n_v}=\mathfrak d_{g,n}+(d_Y-1)|E|.
\]
Every vertex has an ordinary flag from a marking or an edge.
Since legs cannot lower degree, the pure degree forces equality at
every vertex. In $\mathsf M\cV^+$ a GW marking selects
level~$\infty$. Edges join equal levels by \eqref{eq:edgeprop},
so every central vertex lies at level~$\infty$ by connectedness.

\subsection{Ancestors and descendants}\label{sec:wanc}
Write $\cA^{\CY}$ and $\cA^{\LG}$ for the primary shifts of
$\Omega^{\CY}$ and $Q_{\mathrm{an}}^*\Omega^{\LG}$ as in
Section~\ref{sec:degree}.

\begin{theorem}[Weighted stable ancestors]\label{thm:wanc}
For all $l_i\ge3$ the matrix $R_{\mathrm{CL}}=S_{\CY}^{\cont} U S_{\LG}^{-1}$
on ordinary states is a homogeneous upper triangular isometry
with $R_{\mathrm{CL}}(z)e_J=\xi\one_{\CY}$. For $2g-2+n>0$ and arbitrary
inputs we have on $\M_{g,n}$
\begin{equation}\label{eq:wanc}
 \boxed{\xi^{2-2g-n}(\cA^{\CY}_{g,n})^{\cont}
   =\big((R_{\mathrm{CL}}\oplus R_{\mathrm{prim}})\cA^{\LG}\big)_{g,n}.}
\end{equation}
At these shifts both $S$-matrices preserve the ordinary states
and restrict to the identity on primitive states.
The constant primitive block contributes only at legs.
For ambient inputs the graph sum reduces to
$(R_{\mathrm{CL}}\cA^{\LG})_{g,n}$, with the full diagonal at
nonseparating nodes inside a pure vertex.
\end{theorem}

The independent $\mu_D$-torsor in each pure theory scales
pairings by $1/D$ and classes after pushforward by $D^{2g-1}$
if $\prod_j\chi(c_j)=1$. Vary one ordinary lift to enforce this
condition. Primary shifts have trivial extra labels.

Ordinary legs preserve extra labels and edges pair inverses.
The vertex conditions leave one free label per edge off a
spanning tree of $\Gamma$. Thus the factor
$D^{b_1(\Gamma)+|E|+\sum_v(2g_v-1)}=D^{2g-1}$ cancels on each graph.

After descent, if no marking is ordinary, insert $\xi z\one_{\CY}$.
Its $\LG$ leg is $z e_J$. Forget this marking and cancel the dilaton
factor $2g-2+n$ as in Section~\ref{sec:degree}.

For Step~5 apply \eqref{eq:legsquant} in algebraic $\LG$ coordinates, using
\[
 (S_{\CY}^{\cont})^{-1}(R_{\mathrm{CL}}\oplus R_{\mathrm{prim}})S_{\LG}
     =U\oplus R_{\mathrm{prim}}=\UU_{\LG}Q_{\mathrm{an}}.
\]
The primitive block acts by substitution in \eqref{eq:heat}.
Apply \eqref{eq:scaled} to the full map \eqref{eq:weightedfull}
at the centers \eqref{eq:wcenters} with the GW potential of $\Y$.
By \eqref{eq:weightedU}, $\arg\xi(0)=\arg\omega+\pi/D$.
Take $\log\xi$ principal near zero. In the dilaton equation
\eqref{eq:natural} use the superdimension before the age shifts,
\begin{equation}\label{eq:wconstant}
 24d_1(G)=\operatorname{sdim}\sH_{\CY}=
 \frac1{|G|}\sum_{x,y\in G}
           \prod_{i\in I_x\cap I_y}(1-l_i).
\end{equation}

For $G=\langle J\rangle$ the ordinary ranks and constants are
\[
\renewcommand{\arraystretch}{1.15}
\begin{array}{@{}lccccc@{}}
 (a_i)&D& k\text{ with }J^k\text{ narrow}
      &\text{rank}&\omega&d_1(G)\\ \hline
 (1,1,1,1,1)&5&1,2,3,4&4&\sqrt5&-25/3\\
 (1,1,1,1,2)&6&1,2,4,5&4&\sqrt6&-17/2\\
 (1,1,2,2,2)&8&1,2,3,5,6,7&6&\sqrt8&-7
\end{array}
\]
On the octic $J^4$ fixes three coordinates, giving $\one_{J^4}$ and
$H\one_{J^4}$ in degrees one and two. Taking $d=1/2$ and
$\lambda=5/8$ in \eqref{eq:wperiods} gives
\[
 [\one_{J^4}]\tau_{\CY}=96u^{1/2}+O(u^{3/2}),\qquad
 [e_{J^5}]\tau_{\LG}=t^4/1536+O(t^{12}).
\]

\begin{maintheorem}[Weighted Fermat LG/CY]\label{thm:wfinal}
Let $W=\sum_i x_i^{l_i}$ with $l_i=D/a_i\in\Z_{\ge3}$ for all $i$
and $\langle J\rangle\subseteq G\subseteq\prod_i\mu_{l_i}$.
Continue the unreduced GW theory of $\Y$ from small to large positive
$u$ above $\prod_i a_i^{a_i}/D^D$ and put $t=u^{-1/D}$.
At the centers \eqref{eq:wcenters}, the graded symplectic map
\eqref{eq:weightedfull} identifies the full genus-zero cone germs
and all-genus descendant potentials,
\[
 \boxed{\mathcal L_{\CY}^{\cont}=\UU_{\LG}\mathcal L_{\LG},\qquad
 \cD_{\CY}^{\cont}=\widehat{\UU_{\LG}}\cD_{\LG}.}
\]
With the lift fixed by \eqref{eq:scaled} and \eqref{eq:wconstant}, the second identity holds
coefficientwise in any finite set of polynomial descendant directions,
including primitive ones.
\end{maintheorem}


\begin{thebibliography}{99}
\setlength{\rightskip}{0pt plus 2em}
\setlength{\itemsep}{2.5pt plus .5pt}

\bibitem{BRZ}
A.~Buryak, P.~Rossi and D.~Zvonkine,
\doi{10.2140/gt.2024.28.2793}{Moduli spaces of residueless
meromorphic differentials and the KP hierarchy},
Geom. Topol. \textbf{28} (2024), 2793--2824. \arx{2110.01419}.

\bibitem{Gap}
H.-L.~Chang, S.~Guo, L.~You and H.~Zhang,
\emph{Conifold gap for the quintic threefold}, preprint (2026),
\arx{2609.13921v2}.

\bibitem{CGL}
H.-L.~Chang, S.~Guo and J.~Li,
\doi{10.4007/annals.2021.194.3.1}{Polynomial structure of
Gromov--Witten potential of quintic $3$-folds}, Ann. of Math. (2) \textbf{194} (2021),
585--645. \arx{1809.11058v1}.

\bibitem{NMSP}
H.-L.~Chang, S.~Guo, J.~Li and W.-P.~Li,
\doi{10.2140/gt.2021.25.775}{The theory of $N$-mixed-spin-$P$ fields},
Geom. Topol. \textbf{25} (2021), 775--811. \arx{1809.08806v2}.

\bibitem{BCOV}
H.-L.~Chang, S.~Guo and J.~Li,
\doi{10.1215/00127094-2025-0038}{BCOV Feynman rule of the quintic threefold},
Duke Math. J. \textbf{175} (2026), 607--675. \arx{1810.00394v2}.

\bibitem{GenusOne}
H.-L.~Chang, S.~Guo, W.-P.~Li and J.~Zhou,
\doi{10.1093/imrn/rny201}{Genus-one Gromov--Witten invariants of
quintic three-folds via MSP localization},
Int. Math. Res. Not. IMRN \textbf{2020} (2020), 6347--6390. \arx{1711.10118v1}.

\bibitem{CLp}
H.-L.~Chang and J.~Li,
\doi{10.1093/imrn/rnr186}{Gromov--Witten invariants of stable maps with fields},
Int. Math. Res. Not. IMRN \textbf{2012} (2012), 4163--4217. \arx{1101.0914v1}.

\bibitem{Van}
H.-L.~Chang and J.~Li,
\doi{10.1093/imrn/rnaa049}{A vanishing associated with irregular MSP fields},
Int. Math. Res. Not. IMRN \textbf{2020} (2020), 7347--7396. \arx{1708.02902v1}.

\bibitem{CLL}
H.-L.~Chang, J.~Li and W.-P.~Li,
\doi{10.1007/s00222-014-0549-5}{Witten's top Chern class via
cosection localization}, Invent. Math. \textbf{200} (2015), 1015--1063.
\arx{1303.7126v1}.

\bibitem{MSP}
H.-L.~Chang, J.~Li, W.-P.~Li and C.-C.~M.~Liu,
\doi{10.4310/CJM.2019.v7.n3.a3}{Mixed-spin-$P$ fields of Fermat polynomials},
Camb. J. Math. \textbf{7} (2019), 319--364. \arx{1505.07532v2}.

\bibitem{MSPR}
H.-L.~Chang, J.~Li, W.-P.~Li and C.-C.~M.~Liu,
\doi{10.4310/jdg/1645207466}{An effective theory of GW and FJRW
invariants of quintics Calabi--Yau manifolds},
J. Differential Geom. \textbf{120} (2022), 251--306. \arx{1603.06184v2}.

\bibitem{Survey}
H.-L.~Chang, J.~Li, W.-P.~Li and C.-C.~M.~Liu,
\emph{A survey on mixed spin $P$-fields}, \arx{1603.02092v1}.

\bibitem{Physics}
H.-L.~Chang, J.~Li, W.-P.~Li and C.-C.~M.~Liu,
\emph{On the mathematics and physics of mixed spin $P$-fields},
\arx{1907.06152v1}.

\bibitem{CJW}
Q.~Chen, F.~Janda and R.~Webb,
\doi{10.1016/j.aim.2021.107781}{Virtual cycles of stable (quasi-)maps with fields},
Adv. Math. \textbf{385} (2021), 107781. \arx{1911.09825v2}.

\bibitem{CIR}
A.~Chiodo, H.~Iritani and Y.~Ruan,
\doi{10.1007/s10240-013-0056-z}{Landau--Ginzburg/Calabi--Yau correspondence,
global mirror symmetry and Orlov equivalence},
Publ. Math. Inst. Hautes \'Etudes Sci. \textbf{119} (2014), 127--216.
\arx{1201.0813v3}.

\bibitem{CR}
A.~Chiodo and Y.~Ruan,
\doi{10.1007/s00222-010-0260-0}{Landau--Ginzburg/Calabi--Yau correspondence
for quintic three-folds via symplectic transformations},
Invent. Math. \textbf{182} (2010), 117--165. \arx{0812.4660v3}.

\bibitem{State}
A.~Chiodo and Y.~Ruan,
\doi{10.1016/j.aim.2011.04.011}{LG/CY correspondence: the state space isomorphism},
Adv. Math. \textbf{227} (2011), 2157--2188. \arx{0908.0908v2}.

\bibitem{CRglobal}
A.~Chiodo and Y.~Ruan,
\doi{10.5802/aif.2795}{A global mirror symmetry framework for the
Landau--Ginzburg/Calabi--Yau correspondence},
Ann. Inst. Fourier (Grenoble) \textbf{61} (2011), 2803--2864.
\arx{1307.0939v1}.

\bibitem{FJR}
H.~Fan, T.~J.~Jarvis and Y.~Ruan,
\doi{10.4007/annals.2013.178.1.1}{The Witten equation, mirror symmetry,
and quantum singularity theory},
Ann. of Math. (2) \textbf{178} (2013), 1--106.
\arx{0712.4021v4}.

\bibitem{Giv}
A.~B.~Givental,
\doi{10.17323/1609-4514-2001-1-4-551-568}{Gromov--Witten invariants
and quantization of quadratic Hamiltonians},
Mosc. Math. J. \textbf{1} (2001), 551--568. \arx{math/0108100}.

\bibitem{GVW}
B.~R.~Greene, C.~Vafa and N.~P.~Warner,
\doi{10.1016/0550-3213(89)90471-9}{Calabi--Yau manifolds and
renormalization group flows},
Nucl. Phys. B \textbf{324} (1989), 371--390.

\bibitem{GR}
S.~Guo and D.~Ross,
\doi{10.1112/S0010437X19007231}{The genus-one global mirror theorem for the
quintic $3$-fold}, Compos. Math. \textbf{155} (2019), 995--1024.
\arx{1703.06955v1}.

\bibitem{GRspin}
S.~Guo and D.~Ross,
\doi{10.14231/AG-2019-013}{Genus-one mirror symmetry in the Landau--Ginzburg model},
Algebr. Geom. \textbf{6} (2019), 260--301.

\bibitem{PPZ}
R.~Pandharipande, A.~Pixton and D.~Zvonkine,
\doi{10.1090/S0894-0347-2014-00808-0}{Relations on $\M_{g,n}$
via $3$-spin structures}, J. Amer. Math. Soc. \textbf{28}
(2015), 279--309. \arx{1303.1043v3}.

\bibitem{Lei}
P.~Lei,
\emph{MSP theory for smooth Calabi--Yau threefolds in weighted
$\mathbb P^4$}, \arx{2409.11660v1}.

\bibitem{VW}
C.~Vafa and N.~Warner,
\doi{10.1016/0370-2693(89)90473-5}{Catastrophes and the
classification of conformal theories},
Phys. Lett. B \textbf{218} (1989), 51--58.

\bibitem{Witten}
E.~Witten,
\doi{10.1016/0550-3213(93)90033-L}{Phases of $N=2$ theories in two dimensions},
Nucl. Phys. B \textbf{403} (1993), 159--222. \arx{hep-th/9301042}.

\bibitem{Zhang}
H.~Zhang, \doi{10.14711/thesis-hdl152337}{Structures of higher genus
quantum singularity theory via mixed spin $P$-field theory},
Ph.D. thesis, Hong Kong University of Science and Technology, 2025.

\end{thebibliography}
\end{document}